\RequirePackage{fix-cm}
\documentclass[smallextended,envcountsect,envcountsame]{svjour3}
\renewcommand{\makeheadbox}{}
\smartqed
\journalname{}
\renewcommand{\subclassname}{\textbf{Mathematics Subject Classification (2020)}\enspace}
\usepackage[T1]{fontenc}
\usepackage{amsmath,amssymb,mathtools}
\usepackage{booktabs,array}
\usepackage{graphicx}
\usepackage{pgfplots}
\usepgfplotslibrary{groupplots}

\definecolor{rsoblue}{HTML}{0072B2}
\definecolor{rsoorange}{HTML}{D55E00}
\definecolor{rsogreen}{HTML}{009E73}
\definecolor{rsopurple}{HTML}{CC79A7}
\pgfplotsset{compat=1.18,rso axis/.style={
  scale only axis,
  axis x line*=bottom,axis y line*=left,
  tick align=outside,tick pos=left,
  minor tick length=0pt,
  label style={font=\footnotesize},
  tick label style={font=\scriptsize},
  title style={font=\footnotesize,yshift=2pt},
  legend style={font=\scriptsize,draw=black!25,fill=white,cells={anchor=west},inner sep=3pt},
  legend image post style={scale=.8},
  grid=major,major grid style={black!12,line width=.2pt},
  line width=.7pt,mark size=1.7pt,
  every axis plot/.append style={mark=none},
  cycle list={{black,mark=none}},
  scaled ticks=false,
  enlarge x limits=.03,enlarge y limits=.05,
}}

\usepackage{placeins}
\usepackage{microtype}
\usepackage{cite}
\usepackage{xurl}
\usepackage{etoolbox}
\AtEndEnvironment{proof}{\qed}
\usepackage{xcolor}
\usepackage[colorlinks=true,allcolors=black]{hyperref}
\newcommand{\R}{\mathbb{R}}
\newcommand{\N}{\mathbb{N}}
\newcommand{\F}{\mathcal{F}}
\renewcommand{\Finv}{\mathcal{F}^{-1}}
\newcommand{\norm}[1]{\lVert#1\rVert}
\newcommand{\dd}{\,\mathrm{d}}
\numberwithin{equation}{section}
\allowdisplaybreaks[1]

\begin{document}
\title{Analytical and semi-analytical benchmarks for fractional powers of the shifted Laplacian}
\titlerunning{Benchmarks for fractional powers of the shifted Laplacian}
\author{Han Xiao \and Mengxue Bai \and Wenyu Lei}
\authorrunning{H. Xiao \and M. Bai \and W. Lei}
\institute{Han Xiao, Wenyu Lei (corresponding author)
  \at School of Mathematical Sciences, University of Electronic Science
  and Technology of China, Chengdu, China\\
  \email{3058513254@qq.com} (Han Xiao)\\
  \email{wenyu.lei@uestc.edu.cn} (Wenyu Lei)
  \and Mengxue Bai
  \at School of Mathematics, Southwest Minzu University, Chengdu, China\\
  \email{mengxuebai@163.com}}
\date{}
\maketitle

\begin{abstract}
  We construct analytical and semi-analytical pairs of solutions and right-hand side functions for the exterior Dirichlet problem associated with the fractional power of the shifted Laplacian $(\kappa^2-\Delta)^s$, where $\kappa>0$ and $0<s<1$. These pairs provide explicit exact solutions with homogeneous exterior boundary conditions and computable right-hand side functions for verifying numerical methods for nonlocal problems. In one dimension, compactly supported polynomial--hyperbolic functions yield finite Bessel-kernel representations through recursive Fourier formulas. In two and three dimensions, radial polynomial bumps $u_n(x)=(1-|x|^2)_+^n$ admit heat representations leading to a numerical approximation by sinc quadrature. We provide two approaches: a direct approach and a split approach using the integral fractional Laplacian $(-\Delta)^s$. We show that both schemes converge exponentially in the pointwise sense, while the second approach has a better decay rate. Numerical tests show the accuracy and the computational cost at interior, boundary, and exterior sample points. Finite element experiments in one, two, and three dimensions demonstrate the use of the benchmark pairs, showing second-order convergence in the $L^2$-norm for selected analytical solutions.
\end{abstract}

\section{Introduction}\label{sec:introduction}

We are considering numerical approximations for the following nonlocal problem: given a data function $f$ defined in a bounded Lipschitz domain $\Omega\subset \mathbb R^d$, we want to find a solution $u$ defined in $\mathbb R^d$ satisfying
\begin{equation}\label{eq:intro-problem}
  \begin{aligned}
    (\kappa^2 - \Delta)^s u & = f, &  & \text{in }\Omega,   \\
    u                       & = 0, &  & \text{in }\Omega^c,
  \end{aligned}
\end{equation}
where $\kappa>0$, $0<s<1$,
and $L_\kappa=\kappa^2-\Delta$ is the whole-space shifted Laplacian.
Its fractional power $L_\kappa^s$ is defined by
\begin{equation}\label{eq:intro-multiplier}
  L_\kappa^s v
  :=\Finv\bigl[(\kappa^2+|\xi|^2)^s\F v(\xi)\bigr] ,
\end{equation}
where $\F$ denotes the Fourier transform.
For $\kappa = 0$, the operator $L_\kappa^s = (-\Delta)^s$ becomes the classical integral fractional Laplacian.
The operator $L_\kappa^s$ has a direct interpretation in mathematical physics
and probability. When $s=1/2$, subtracting the rest energy
$\kappa$ yields the nondimensional quasi-relativistic kinetic-energy
symbol $\sqrt{\kappa^2+|\xi|^2}-\kappa$;
see~\cite[Section~2.3]{KaletaKwasnickiMalecki2013}.
For a massive particle confined by an infinite square well, the
corresponding Hamiltonian acts on functions that vanish outside the
interval $(-a,a)$;
see~\cite[Section~2.1]{KaletaKwasnickiMalecki2013}. Kaleta, Kwa\'snicki and
Ma\l{}ecki (cf. \cite[Section~2.1]{KaletaKwasnickiMalecki2013})
study its eigenvalue asymptotics and
eigenfunction properties.
For general $s\in (0,1)$, the generator of the corresponding relativistic stable
process is $\kappa^{2s}-L_\kappa^s$ (cf. \cite[Section~2]{ByczkowskiMaleckiRyznar2009}).
Consequently, $-L_\kappa^s$ generates this jump process with an additional
constant killing rate $\kappa^{2s}$. Bessel potentials and explicit half-space
Poisson and Green kernels for the shifted operator are developed
in~\cite{ByczkowskiMaleckiRyznar2009}.
These models motivate the development and analysis of numerical
approximation schemes for nonlocal problems on bounded domains.

Several numerical approaches provide useful starting points. For the integral fractional Laplacian, Acosta and
Borthagaray~\cite{AcostaBorthagaray2017} analyze linear finite elements on
quasi-uniform and graded meshes. Bonito, Lei and
Pasciak~\cite{BonitoLeiPasciak2019Integral} approximate the Dunford-Taylor representation of the
bilinear form by sinc quadrature, solve the resulting whole-space
elliptic problems on truncated domains, and discretize them using finite
element methods. Both of the above approaches can be applied to the problem \eqref{eq:intro-problem} (cf. \cite{ruzayqat2026whittle, XiaoLei2026PseudoRelativistic}).
Verification of these methods requires benchmarks with analytic solutions together with computable RHS functions.

For the integral fractional Laplacian $(-\Delta)^s$, Dyda~\cite{Dyda2012} computes
its action on compactly supported power functions inside a ball.
Dyda, Kuznetsov and Kwa\'snicki~\cite{DydaKuznetsovKwasnicki2017}
develop more general formulas involving Meijer $G$-functions and
solid harmonics. These results concern the multiplier $|\xi|^{2s}$ and we shall
use the corresponding explicit forcing as one component of our
construction for $\kappa>0$. The Poisson and Green kernels
in~\cite{ByczkowskiMaleckiRyznar2009} concern the shifted operator
on a half-space. However, they do not directly provide the explicit
solution--RHS pairs.

The contribution of this paper is the construction of computable solution--RHS pairs for
problem \eqref{eq:intro-problem}. In one dimension, we derive coupled Fourier
recurrences for
$u_n(x)=(1-x^2)^n\cosh(\kappa x)\mathbf1_{(-1,1)}(x)$,
$n\ge1$. The recurrences express the transforms through inverse
powers of $\kappa^2+|\xi|^2$ and lead to finite forcing formulas
in translated Bessel-potential kernels and their derivatives.
Thus the kernels are classical, while the recurrences specify how
to assemble them for this polynomial--hyperbolic family.
We provide explicit formulas for $n=1$ and $n=2$ in Section~\ref{sec:one-dimensional}.

For the radial bumps $u_n(x)=(1-|x|^2)^n \mathbf1_{B(0,1)}(x)$ in two and three
dimensions, we reduce the classical heat-semigroup
representation~\cite{StingaTorrea2010} to radial integrals. This leads to a double integral,
whose outer integral is approximated by sinc quadrature and whose inner integral
is evaluated using standard Gaussian quadrature.
For the outer integral, we provide two approaches. The first discretizes the
full semigroup formula, and the second separates the explicit term
$b_n=(-\Delta)^s u_n$ from the correction term $R_n$. Using the
convergence theory in \cite{TrefethenWeideman2014}, we analyze the strip
analyticity of the corresponding integrands and derive spatially uniform truncation
bounds.
We show in Proposition~\ref{prop:2d-sinc} that, for the direct formulation, the pointwise error decays exponentially when $n\ge 2$ (in which case $u_n\in W^{2,\infty}(\R^d)$).
We note that for $n=1$, the constant in the error bound may degenerate near the boundary of the unit ball; see Section~\ref{rem:n1-sinc}.
On the other hand, the second scheme admits a global estimate under weaker
assumptions. Proposition~\ref{prop:correction-sinc} provides
a global sinc error estimate for every
$u\in L^1(\R^d)\cap L^\infty(\R^d)$, without a second-derivative
assumption. After the substitution $t=e^y$ in the heat integral,
its positive tail decays as $e^{-(s+d/2)y}$, compared with
$e^{-sy}$ for the direct formulation. Thus the resulting balanced rule
requires fewer positive sinc quadrature nodes for the same quadrature error
scale. For $n=1$, the correction estimate remains uniform up to the
support boundary, while any singularity of the full forcing is
contained in the explicit term $b_1$. We complement the outer sinc quadrature
estimates with a stable evaluation strategy based on Gaussian quadrature for the
inner heat integral at points inside, on, and outside the unit ball. This strategy
combines a partition adapted to the localized Gaussian kernel, scaled Bessel
functions, and an interior replacement that avoids cancellation for small values
of the integration parameter. We refer to Section~\ref{sec:two-dimensional} for more implementation details.

Numerical experiments compare the accuracy and computational cost
of the two forcing evaluations in two dimensions at interior,
boundary, and exterior points. Finite element tests on the interval,
disk, and ball use these independently evaluated right-hand sides
to assess a numerical solver and exhibit second-order $L^2$
convergence for the selected solutions with $n=2$.

This paper is organized as follows. Section~\ref{sec:one-dimensional}
develops the one-dimensional formulas.
Section~\ref{sec:two-dimensional} derives and analyzes the evaluation
of the RHS function in two and three dimensions.
Section~\ref{sec:numerics} presents the right-hand side function evaluation tests
and the one-, two-, and three-dimensional finite element experiments.
We summarize our findings in Section~\ref{sec:conclusion}.

\section{One-dimensional case}
\label{sec:one-dimensional}
In this section, given any fractional power $s\in (0,1)$ and $\Omega = (-1,1)$, we shall derive the right-hand side data $f$ in \eqref{eq:intro-problem} when the solution is given by
\[
  u_n(x)=(1-x^2)^n\cosh(\kappa x)\mathbf1_{(-1,1)}(x),\quad n\in \mathbb N_+ .
\]
Here we note that the Fourier transform $\F$ is defined as follows,
\begin{equation}\label{eq:1d Fourier transform}
  \begin{aligned}
    \hat f(\xi) & = \mathcal{F}(f)(\xi)
    =\int_{-\infty}^{+\infty}f(x)e^{-i\xi x}\,dx, \\
    f(x)        & = \mathcal{F}^{-1}(\hat f)(x)
    = \frac{1}{2\pi}\int_{-\infty}^{+\infty}\hat f(\xi)e^{i\xi x}\,d\xi.
  \end{aligned}
\end{equation}
Notice that $(1-x^2)^n\cosh(\kappa x)$ is even, so it follows from \eqref{eq:1d Fourier transform} that
\[
  \widehat{u}_n(\xi) = \int_{-1}^{1} (1-x^2)^n \cosh(\kappa x) \cos(\xi x) \, dx.
\]
The following proposition provides the explicit formula for $\widehat{u}_n$:
\begin{proposition}\label{prop:ak}
  For any nonnegative integer $n$, we have the following relation for $\widehat{u}_n(\xi)$:
  \begin{align*}
    \widehat{u}_0(\xi) & = 2\left( \frac{\kappa}{\xi^2 + \kappa^2}\sinh(\kappa)\cos(\xi) + \frac{\xi}{\xi^2 + \kappa^2}\cosh(\kappa)\sin(\xi) \right),                                          \\
    \widehat{u}_1(\xi) & =- 4\cosh(\kappa)\frac{\cos(\xi)}{\xi^2 + \kappa^2} + 4\kappa\left(2\kappa\cosh(\kappa) + 3\sinh(\kappa)\right)\frac{\cos(\xi)}{(\xi^2 + \kappa^2)^2}                  \\*
                       & \quad- 16\kappa^3\sinh(\kappa)\frac{\cos(\xi)}{(\xi^2 + \kappa^2)^3}                                                                                                   \\*
                       & \quad+ \left(4\cosh(\kappa) + 8\kappa\sinh(\kappa)\right)\frac{\xi\sin(\xi)}{(\xi^2 + \kappa^2)^2} - 16\kappa^2\cosh(\kappa)\frac{\xi\sin(\xi)}{(\xi^2 + \kappa^2)^3}, \\
    \widehat{u}_n(\xi) & = \left( \frac{2n(2n-1)}{\xi^2 + \kappa^2} - \frac{4n(2n-1)\kappa^2}{(\xi^2 + \kappa^2)^2} \right) \widehat{u}_{n-1}(\xi)                                              \\*
                       & \quad- \left( \frac{4n(n-1)}{\xi^2 + \kappa^2} - \frac{8n(n-1)\kappa^2}{(\xi^2 + \kappa^2)^2} \right) \widehat{u}_{n-2}(\xi)                                           \\*
                       & \quad- \frac{4n(2n-1)\kappa\xi}{(\xi^2 + \kappa^2)^2} \widehat{v}_{n-1}(\xi) + \frac{8n(n-1)\kappa\xi}{(\xi^2 + \kappa^2)^2} \widehat{v}_{n-2}(\xi), \quad n \ge 2.
  \end{align*}
  Here $\widehat{v}_n(\xi) = \int_{-1}^{1} (1-x^2)^n \sinh(\kappa x) \sin(\xi x) \, dx$ can be recursively computed by
  \begin{align*}
    \widehat{v}_0(\xi) & = 2\left(\frac{\kappa}{\xi^{2}+\kappa^{2}}\cosh(\kappa)\sin (\xi)-\frac{\xi}{\xi^{2}+\kappa^{2}}\sinh(\kappa)\cos (\xi)\right),                                                      \\
    \widehat{v}_1(\xi) & = -\left(8\kappa\cosh(\kappa)+4\sinh(\kappa)\right)\frac{\xi\cos(\xi)}{(\xi^{2}+\kappa^{2})^{2}} + 16\kappa^{2}\sinh(\kappa)\frac{\xi\cos(\xi)}{(\xi^{2}+\kappa^{2})^{3}}            \\*
                       & \quad- 4\sinh(\kappa)\frac{\sin(\xi)}{\xi^{2}+\kappa^{2}}                                                                                                                            \\*
                       & \quad + \left(12\kappa\cosh(\kappa)+8\kappa^{2}\sinh(\kappa)\right)\frac{\sin(\xi)}{(\xi^{2}+\kappa^{2})^{2}} - 16\kappa^{3}\cosh(\kappa)\frac{\sin(\xi)}{(\xi^{2}+\kappa^{2})^{3}}, \\
    \widehat{v}_n(\xi) & = \left( \frac{2n(2n-1)}{\xi^2 + \kappa^2} - \frac{4n(2n-1)\kappa^2}{(\xi^2 + \kappa^2)^2} \right) \widehat{v}_{n-1}(\xi)                                                            \\*
                       & \quad- \left( \frac{4n(n-1)}{\xi^2 + \kappa^2} - \frac{8n(n-1)\kappa^2}{(\xi^2 + \kappa^2)^2} \right) \widehat{v}_{n-2}(\xi)                                                         \\*
                       & \quad + \frac{4n(2n-1)\kappa\xi}{(\xi^2 + \kappa^2)^2} \widehat{u}_{n-1}(\xi) - \frac{8n(n-1)\kappa\xi}{(\xi^2 + \kappa^2)^2} \widehat{u}_{n-2}(\xi), \quad n \ge 2.
  \end{align*}
  Moreover, for every $n\ge1$, $\widehat{u}_n(\xi)$ is a finite linear combination of
  \[
    \frac{\cos(\xi)}{(\xi^2 + \kappa^2)^\alpha} \quad\text{and}\quad \frac{\xi\sin(\xi)}{(\xi^2 + \kappa^2)^\beta},
  \]
  where $\alpha \ge 1$ and $\beta \ge 2$ are both integers.
\end{proposition}

\begin{proof}
  For $H\in\{\cosh,\sinh\}$ and $T\in\{\cos,\sin\}$, we have
  \begin{equation*}
    \int H(\kappa x)T(\xi x)\,dx
    = \frac{\kappa H'(\kappa x)T(\xi x)-\xi H(\kappa x)T'(\xi x)}{\kappa^2+\xi^2}+C,
  \end{equation*}
  since $H''=H$ and $T''=-T$. The formulas for $n=0,1$ follow by elementary integration using this identity.

  To sketch the derivation of the recurrence for $\widehat{u}_n$, set
  $p_n(x)=(1-x^2)^n$ and $D=\kappa^2+\xi^2$.
  For $n\ge2$, we have $p_n(\pm1)=p_n'(\pm1)=0$. So two integrations by parts give
  \[
    \widehat{u}_n(\xi)
    =\frac{1}{D^2}\int_{-1}^1 p_n''(x)
    \bigl[(\kappa^2-\xi^2)\cosh(\kappa x)\cos(\xi x)
      +2\kappa\xi\sinh(\kappa x)\sin(\xi x)\bigr]\,dx.
  \]
  Substituting
  \[
    p_n''=4n(n-1)p_{n-2}-2n(2n-1)p_{n-1}
  \]
  and using $\kappa^2-\xi^2=2\kappa^2-D$ yields the stated recurrence for
  $\widehat{u}_n$. The recurrence for $\widehat{v}_n$ follows in the same way.

  For the final assertion, we use simultaneous induction on $\widehat{u}_n$
  and $\widehat{v}_n$. The formulas for $n=0,1$ show that $\widehat{u}_n$
  is a finite linear combination of $\cos(\xi)/D^\alpha$ and
  $\xi\sin(\xi)/D^\beta$, while $\widehat{v}_n$ is a finite linear
  combination of $\sin(\xi)/D^\alpha$ and $\xi\cos(\xi)/D^\beta$.
  For $n\ge2$, assume these representations hold at indices $n-1$ and $n-2$.
  The recurrence formula for $\widehat u_n$ shows each of $\widehat u_{n-1}$
  and $\widehat u_{n-2}$ is multiplied by $cD^{-1}$ or $cD^{-2}$, namely keep the linear
  combination of $\frac{\cos(\xi)}{(\xi^2 + \kappa^2)^\alpha}$ and $\frac{\xi\sin(\xi)}{(\xi^2 + \kappa^2)^\beta}$. For the terms $\widehat v_{n-1}$ and $\widehat v_{n-2}$, the coefficients are in the form $c\xi D^{-2}$. By the induction assumption for $\widehat v_{n-1}$ and $\widehat v_{n-2}$ and the relation
  \[
    \frac{\xi^2}{D^{\beta+2}}
    =\frac{1}{D^{\beta+1}}-\frac{\kappa^2}{D^{\beta+2}},
    \qquad \beta\ge1,
  \]
  we can still preserve the desired representation. Similarly, we can derive the representation for $\widehat v_n$. The proof is complete.
\end{proof}

Let the right-hand side function $f_n(x) = \mathcal{F}^{-1}((\xi^2+\kappa^2)^s\widehat{u}_n)(x)$. It follows from Proposition~\ref{prop:ak} that, to obtain a closed formula for $f_n(x)$, it suffices to derive the explicit formulas for
\[
  \mathcal{F}^{-1}\left(\frac{\cos(\xi)}{(\xi^{2}+\kappa^{2})^{\alpha-s}}\right) \quad\text{and}\quad
  \mathcal{F}^{-1}\left(\frac{\xi \sin(\xi)}{(\xi^2+\kappa^2)^{\beta-s}}\right)
\]
for any integers $\alpha \ge 1$ and $\beta \ge 2$. To this end, let $\nu=\gamma-1/2$ and we invoke the formula (cf. \cite[17.34.7]{gradshteyn2014table})
\[
  \mathcal{F}\left(|x|^{\nu}K_{\nu}(\kappa|x|)\right)(\xi)=\sqrt{\pi}\,\Gamma\left(\nu+\frac{1}{2}\right)(2\kappa)^{\nu}\left(\xi^{2}+\kappa^{2}\right)^{-\nu-1/2}, \quad \nu>-\frac{1}{2}.
\]
Here $K_\nu$ is the modified Bessel function of the second kind. Therefore,
\begin{equation}\label{G_gamma}
  G_{\gamma}(x):=\mathcal{F}^{-1}\left(\frac{1}{(\xi^{2}+\kappa^{2})^{\gamma}}\right)(x)=\frac{|x|^{\gamma-1/2}K_{\gamma-1/2}(\kappa|x|)}{\sqrt{\pi}\,\Gamma(\gamma)(2\kappa)^{\gamma-1/2}}, \quad \gamma>0.
\end{equation}

Using the shift and derivative rules and \eqref{G_gamma} yields
\begin{equation}\label{shift and derivative rules}
  \begin{aligned}
    \mathcal{F}^{-1}\left(\frac{e^{ix_0\xi}}{(\xi^{2}+\kappa^{2})^{\gamma}}\right)(x)
     & =G_{\gamma}(x+x_0), \\
    \mathcal{F}^{-1}\left(\frac{\xi}{(\xi^{2}+\kappa^{2})^{\gamma}}\right)(x)
     & =-iG_\gamma'(x).
  \end{aligned}
\end{equation}
Note that $\cos\xi=(e^{i\xi}+e^{-i\xi})/2$ and $\sin\xi=(e^{i\xi}-e^{-i\xi})/2i$, so from \eqref{shift and derivative rules} we obtain that
\begin{equation}\label{eq:ingradient-1}
  \mathcal{F}^{-1}\left(\frac{\cos\xi}{(\xi^{2}+\kappa^{2})^{\alpha-s}}\right)=\frac{1}{2}\left[G_{\alpha-s}(x+1)+G_{\alpha-s}(x-1)\right], \quad \alpha \ge 1,
\end{equation}
and
\begin{equation}\label{eq:ingradient-2}
  \begin{aligned}
    \mathcal{F}^{-1}\left(\frac{\xi\sin\xi}{(\xi^{2}+\kappa^{2})^{\beta-s}}\right) & = \frac{1}{2}\left[G_{\beta-s}'(x-1)-G_{\beta-s}'(x+1)\right] \\
                                                                                   & = -\frac14\bigg[\frac{x-1}{\beta-s-1}G_{\beta-s-1}(x-1)       \\
                                                                                   & \qquad\qquad-\frac{x+1}{\beta-s-1}G_{\beta-s-1}(x+1)\bigg],
    \quad \beta \ge 2.
  \end{aligned}
\end{equation}
Here for \eqref{eq:ingradient-2} we used the fact that
$\frac{d}{dr}\left[r^{\nu}K_{\nu}(\kappa r)\right]=-\kappa r^{\nu}K_{\nu-1}(\kappa r)$ with $\nu=\gamma-\tfrac12$ so that for any $x\neq0$,
\[
  G_{\gamma}'(x)=-\frac{x}{2(\gamma-1)}G_{\gamma-1}(x),\quad \gamma > 1,
\]
from which we obtain the last equality above. Hence, inserting the formula \eqref{eq:ingradient-1} and \eqref{eq:ingradient-2} for the inverse Fourier transform of $(\xi^2 + \kappa^2)^s \widehat{u}_n(\xi)$, one can obtain the explicit form of $f_n(x)$. The following examples provide the formulas for $f_1(x)$ and $f_2(x)$.

\begin{example}
  When $n=1$,
  \begin{equation*}
    \begin{aligned}
      f_1(x) & = \sum_{i=0}^{2} a_i\,\bigl[G_{3-s-i}(x+1)+G_{3-s-i}(x-1)\bigr] \\ &\qquad + \sum_{i=0}^{1}\frac{b_i}{2-s-i}\,\bigl[(x+1)G_{2-s-i}(x+1)-(x-1)G_{2-s-i}(x-1)\bigr],
    \end{aligned}
  \end{equation*}
  where the coefficients $\{a_i\}_{i=0}^{2}$ and $\{b_i\}_{i=0}^{1}$ are given by
  \begin{equation*}
    \begin{aligned}
      a_0 & = -8\kappa^{3}\sinh \kappa, & b_0 & = -4\kappa^{2}\cosh \kappa, \\ a_1 &= 2\kappa(2\kappa \cosh \kappa + 3\sinh \kappa), & b_1 &= \cosh \kappa + 2\kappa \sinh \kappa, \\ a_2 &= -2\cosh \kappa.
    \end{aligned}
  \end{equation*}
  When $n=2$,
  \begin{equation*}
    \begin{aligned}
      f_2(x) & = \sum_{j=0}^{3} c_j\,\bigl[G_{5-s-j}(x+1)+G_{5-s-j}(x-1)\bigr] \\ &\qquad + \sum_{j=0}^{3}\frac{d_j}{4-s-j}\,\bigl[(x+1)G_{4-s-j}(x+1)-(x-1)G_{4-s-j}(x-1)\bigr],
    \end{aligned}
  \end{equation*}
  where the coefficients $\{c_j\}_{j=0}^{3}$ and $\{d_j\}_{j=0}^{3}$ are given by
  \begin{equation*}
    \begin{alignedat}{2}
      c_0 &= 384\kappa^{5}\sinh{\kappa},
      &\; d_0 &= 192\kappa^{4}\cosh{\kappa}, \\
      c_1 &= -96\kappa^{3}(2\kappa \cosh{\kappa}+5\sinh{\kappa}),
      &\; d_1 &= -48\kappa^{2}(3\cosh{\kappa}+2\kappa \sinh{\kappa}), \\
      c_2 &= 8\kappa(24\kappa \cosh{\kappa}+(4\kappa^{2}+15)\sinh{\kappa}),
      &\; d_2 &= 4((4\kappa^{2}+3)\cosh{\kappa}+12\kappa \sinh{\kappa}), \\
      c_3 &= -24(\cosh{\kappa}+\kappa \sinh{\kappa}),
      &\; d_3 &= -4\cosh{\kappa}.
    \end{alignedat}
  \end{equation*}
\end{example}

\section{Two- and three-dimensional cases}
\label{sec:two-dimensional}

In the two- and three-dimensional cases, we consider the unit ball
$\Omega=B(0,1)\subset\R^d$ and set the exact solution
\begin{equation}\label{eq:2d-solution}
  u_n(x)=(1-|x|^2)^n\mathbf1_{B(0,1)}(x),
  \qquad n\in\N,\quad n\ge2.
\end{equation}
The corresponding right-hand side function $f_n=L_\kappa^s u_n$ is radial and is
defined on all of $\R^d$.

\subsection{Heat kernel representation and right-hand side evaluation}
Although radial symmetry permits a Hankel-transform representation,
obtaining an explicit formula for $f_n$ by direct inversion is difficult
when $\kappa>0$. We instead use a heat-semigroup representation.
Integration by parts in the Gamma integral gives
\[
  \lambda^s=\frac{s}{\Gamma(1-s)}
  \int_0^\infty t^{-s}(1-e^{-\lambda t})\frac{\dd t}{t},
  \qquad \lambda>0.
\]
Applying this identity to the Fourier symbol gives the standard
semigroup formula~\cite{StingaTorrea2010}
\begin{equation}\label{eq:2d-subordination}
  f(x) = f_n(r)=c_s\int_0^\infty t^{-s}
  \bigl[u_n(r)-e^{-\kappa^2t}(P_tu_n)(r)\bigr]\frac{\dd t}{t},
\end{equation}
where $r=|x|$, $c_s=s/\Gamma(1-s)$, and $P_t=e^{t\Delta}$ is the
free heat semigroup on $\R^d$. Its Gaussian kernel $P_t$ is defined by
\begin{equation}\label{eq:gaussian-kernel}
  (P_tu_n)(x)=\frac{1}{(4\pi t)^{d/2}}
  \int_{B(0,1)}(1-|z|^2)^n e^{-|x-z|^2/(4t)}\dd z.
\end{equation}
For $d=2$, angular integration in polar coordinates yields
\begin{equation}\label{eq:2d-heat}
  (P_tu_n)(r)=\int_0^1(1-q^2)^n
  \frac{q}{2t}e^{-(r^2+q^2)/(4t)}
  I_0\!\left(\frac{rq}{2t}\right)\dd q,
  \qquad r\ge0,
\end{equation}
where $I_0$ is the modified Bessel function of the first kind of order zero.

For $d=3$, noting that $P_tu_n(x) = P_t u_n (r e_1)$, we choose the polar axis along $x$ and write $x=re_1$ and
$z=q\omega$, where $\omega\in \mathbb S^2$. Then
$\dd z=q^2\dd q\dd\omega$ and
$|x-z|^2=r^2+q^2-2rq\omega_1$. Setting $\eta=rq/(2t)$, the angular
factor in the Gaussian kernel is $e^{\eta\omega_1}$. If $\theta$ is
the polar angle, then $\omega_1=\cos\theta$; integration over the
azimuthal angle and the substitution $v=\cos\theta$ yield
\begin{equation}\label{eq:3d-angular-integral}
  \begin{aligned}
    \int_{\mathbb S^2}e^{\eta\omega_1}\dd\omega
     & =2\pi\int_0^\pi e^{\eta\cos\theta}\sin\theta\dd\theta
    =2\pi\int_{-1}^1 e^{\eta v}\dd v                         \\
     & =2\pi\frac{e^\eta-e^{-\eta}}{\eta}
    =4\pi\frac{\sinh\eta}{\eta},\qquad \eta\ne0.
  \end{aligned}
\end{equation}
At $\eta=0$, the ratio $\sinh\eta/\eta$ has the continuous value $1$,
so the angular integral equals $4\pi$. Substituting this angular
integral into \eqref{eq:gaussian-kernel} yields
\begin{equation}\label{eq:3d-heat-sinh}
  \begin{aligned}
    (P_tu_n)(r) & =\frac{1}{(4\pi t)^{d/2}}\int_0^1\int_{\mathbb S^2} q^2(1-q^2)^n e^{-(r^2+q^2-2rq\omega_1)/(4t)}\dd q\dd\omega \\
                & =\frac{1}{2\sqrt\pi\,t^{3/2}}
    \int_0^1q^2(1-q^2)^n e^{-(r^2+q^2)/(4t)}
    \frac{\sinh(rq/(2t))}{rq/(2t)}\dd q,
    \quad r\ge0,
  \end{aligned}
\end{equation}
with the ratio interpreted continuously when $rq=0$.
For $r>0$, expanding $\sinh\eta=(e^\eta-e^{-\eta})/2$ gives
\begin{equation}\label{eq:3d-heat}
  (P_tu_n)(r)=\frac{1}{r\sqrt{4\pi t}}
  \int_0^1q(1-q^2)^n
  \left[e^{-(r-q)^2/(4t)}-e^{-(r+q)^2/(4t)}\right]\dd q,
  \qquad r>0.
\end{equation}
At the origin, its continuous limit is
\begin{equation}\label{eq:3d-heat-origin}
  (P_tu_n)(0)=\frac{1}{2\sqrt{\pi}\,t^{3/2}}
  \int_0^1q^2(1-q^2)^n e^{-q^2/(4t)}\dd q.
\end{equation}
Thus, in both dimensions, the right-hand side can be evaluated on $\mathbb R^d$ by approximating the double integral, namely \eqref{eq:2d-subordination} together with \eqref{eq:2d-heat} and \eqref{eq:3d-heat}. To this end, we first approximate the outer
integral by sinc quadrature and then evaluate each inner radial integral
by standard Gaussian quadrature.

\subsection{Approximating the right-hand side function}
With the change of variables $t=e^y$ and the outer integrand in \eqref{eq:2d-subordination} becomes
\begin{equation}\label{eq:2d-g}
  g(y;r)=e^{-sy}\bigl[u_n(r)-e^{-\kappa^2e^y}(P_{e^y}u_n)(r)\bigr].
\end{equation}
For a quadrature spacing $l>0$ and nonnegative integers $N^-,N^+$, set
$y_j=jl$ and $t_j=e^{jl}$. The outer sinc quadrature rule is given by
\begin{equation}\label{eq:2d-sinc}
  (Q_lf_n)(r)=c_s l\sum_{j=-N^-}^{N^+}t_j^{-s}
  \bigl[u_n(r)-e^{-\kappa^2t_j}(P_{t_j}u_n)(r)\bigr] .
\end{equation}

For every fixed $t>0$, the radial integrands in
\eqref{eq:2d-heat} and \eqref{eq:3d-heat-sinh} are smooth on $[0,1]$.
Indeed, $I_0$ is entire with $I_0(0)=1$, so the two-dimensional
integrand has no singularity at $q=0$. In three dimensions, the factor
$\sinh(\eta)/\eta$ in \eqref{eq:3d-heat-sinh} has a removable
singularity at $\eta=0$,
and \eqref{eq:3d-heat-origin} removes the apparent singularity at $r=0$.
The polynomial factor $(1-q^2)^n$ is smooth at $q=1$ in both dimensions.
Consequently, standard Gauss quadrature applies to the radial
integrals. For small $t$, the Gaussian concentrates on a scale of
$\sqrt t$; the resulting resolution and cancellation issues are
discussed in Remarks~\ref{rem:small-time-evaluation} and
\ref{rem:partition}.

For a stable evaluation of the heat kernel, let us write $P_t u_n(x)$ for $d=2$ as
\begin{equation}\label{eq:2d-scaled-kernel}
  \begin{aligned}
    (P_tu_n)(r) & =\int_0^1(1-q^2)^n H_2(t;r,q)\dd q,\quad\text{with} \\
    H_2(t;r,q)  & =\frac{q}{2t}e^{-(r-q)^2/(4t)}
    \widetilde I_0\!\left(\frac{rq}{2t}\right),
  \end{aligned}
\end{equation}
where $\widetilde I_0(\eta)=e^{-\eta}I_0(\eta)$, $\eta\ge0$, is the
exponentially scaled modified Bessel function. Such form avoids the overflow of $I_0(\eta)$ for large $\eta$; we refer to Remark~\ref{rem:tilde-I-0} for implementation details.

For $d=3$, we use the identity
\begin{equation}\label{eq:3d-scaled-kernel}
  e^{-(r-q)^2/(4t)}-e^{-(r+q)^2/(4t)}
  =e^{-(r-q)^2/(4t)}
  \bigl[-\operatorname{expm1}(-rq/t)\bigr],
\end{equation}
where $\operatorname{expm1}(z)=e^z-1$ is evaluated accurately near zero.
Defining $\Phi(0)=1$ and
$\Phi(\zeta)=-\operatorname{expm1}(-\zeta)/\zeta$ for $\zeta>0$ gives
the continuous kernel
\begin{equation}\label{eq:3d-continuous-kernel}
  H_3(t;r,q)=\frac{q^2}{2\sqrt\pi\,t^{3/2}}
  e^{-(r-q)^2/(4t)}\Phi\!\left(\frac{rq}{t}\right),
  \qquad r,q\ge0.
\end{equation}
This expression agrees with \eqref{eq:3d-heat} for $r>0$ and with
\eqref{eq:3d-heat-origin} at $r=0$, without subtracting nearly equal
exponentials or dividing by $r$.

Now we can apply a composite Gaussian quadrature rule for $P_tu_n(x)$: For each $t_j$ and a fixed evaluation radius $r$, we choose a partition
$0=a_{j,0}<\cdots<a_{j,M_j}=1$, as detailed in
Remark~\ref{rem:partition}. Let $\xi_\nu$ and $\omega_\nu$,
$1\le\nu\le m$, be the nodes and weights of the $m$-point
Gaussian quadrature rule on $[-1,1]$. On each subinterval $[a_{j,p-1},a_{j,p}]$, define the quadrature rule
\[
  q_{jp\nu}=\frac{a_{j,p-1}+a_{j,p}}2
  +\frac{a_{j,p}-a_{j,p-1}}2\xi_\nu,
  \qquad
  W_{jp\nu}=\frac{a_{j,p}-a_{j,p-1}}2\omega_\nu.
\]
The numerical heat kernel is then approximated by
\begin{equation}\label{eq:radial-gauss}
  P_{t_j} u_n (r) \approx \mathcal H_{j,m}^{(d)}(r)=
  \sum_{p=1}^{M_j}\sum_{\nu=1}^m
  W_{jp\nu}(1-q_{jp\nu}^2)^n H_d(t_j;r,q_{jp\nu}),
  \qquad d\in\{2,3\}.
\end{equation}
Combining the outer sinc rule with the inner Gaussian rule gives the
fully discrete right-hand side approximation
\begin{equation}\label{eq:rhs-sinc-gauss}
  \begin{aligned}
    (\widetilde Q_{l,m}f_n)(r) :={} & c_s l
    \sum_{j=-N^-}^{N^+}t_j^{-s}\Bigl[u_n(r)                  \\
                                    & \quad-e^{-\kappa^2t_j}
    \sum_{p=1}^{M_j}\sum_{\nu=1}^m
    W_{jp\nu}(1-q_{jp\nu}^2)^n H_d(t_j;r,q_{jp\nu})\Bigr].
  \end{aligned}
\end{equation}
We end this subsection with the following three remarks.

\begin{remark}[heat kernel evaluation for small $t$]
  \label{rem:small-time-evaluation}
  There are two issues for small $t$ when evaluating the heat kernel:
  (i) the Gaussian factor $e^{-(r-q)^2/(4t)}$ in
  \eqref{eq:2d-scaled-kernel} and \eqref{eq:3d-scaled-kernel} has a peak at $q=r$
  and slopes near the peak behave like $O(1/\sqrt{t})$, so a fixed quadrature
  rule may lose accuracy as $t$ decreases;
  (ii) the difference $w(t,r)=u_n(r)-e^{-\kappa^2t}(P_tu_n)(r)$ may lose accuracy by
  cancellation. We shall resolve the first issue in Remark~\ref{rem:partition}. In terms of the second issue, for a fixed interior point $r<1$, cancellation can be avoided by expanding the heat kernel:
  \begin{equation}\label{eq:small-time-heat}
    w(t,r)=t\bigl[\kappa^2u_n(r)-\Delta u_n(r)\bigr]+O(t^2) .
  \end{equation}
  For instance, when $n=2$, we set $p(x)=(1-|x|^2)^2$ on
  $\R^d$. Since $\Delta^3 p=0$, we compute
  \[
    P_tp(r)=p(r)+t\Delta p(r)+\frac{t^2}{2}\Delta^2p(r)
    =p(r)+t[-4d+4(d+2)r^2]+4d(d+2)t^2.
  \]
  For $0<t<t_0(r)$ and $r<1$, we can approximate $w(t,r)$ by
  \[
    w_c(t,r)=-\operatorname{expm1}(-\kappa^2t)u_2(r)
    -t e^{-\kappa^2t}\bigl[-4d+4(d+2)r^2+4d(d+2)t\bigr].
  \]
  So the above approximation avoids subtracting
  nearly equal quantities. In order to analyze the truncation error of $w_c$, we write
  $u_2=p-h$ with $h=p\mathbf1_{\R^d\setminus B(0,1)}\ge0$.
  If $|x|=r<1$, we have
  \[
    h(x-w)\le(2|w|+|w|^2)^2\mathbf1_{\{|w|\ge\delta\}},
    \qquad \delta=1-r.
  \]
  Splitting the Gaussian exponential into two equal factors and
  integrating the moments of orders $2$, $3$, and $4$ shows that, for
  $0<t\le1$,
  \begin{equation}\label{eq:small-t-replacement-bound}
    0\le w(t,r)-w_c(t,r)
    =e^{-\kappa^2t}(P_th)(x)
    \le C_{d}\,t\,e^{-\delta^2/(8t)},
  \end{equation}
  Here $C_d$ depends only on the dimension. In our numerical
  experiments, for $0\le r<1$, we invoke $w_c(t,r)$ when
  $0<t<t_0(r)$, where
  \[
    t_0(r)=\min\left\{10^{-3},\frac{(1-r)^2}{480}\right\}.
  \]
  For $t\ge t_0(r)$, we evaluate the radial integral using composite
  Gaussian quadrature mentioned below.
\end{remark}

\begin{remark}[a practical radial partition]
  \label{rem:partition}
  For small $t_j$, the Gaussian peak has width $O(\sqrt{t_j})$, so a
  fixed Gaussian quadrature rule on $[0,1]$ may miss it. We therefore use a
  local partition to concentrate quadrature nodes near the peak
  without uniformly refining the whole interval.
  For each $r$ and $t_j$, we choose
  \[
    q_\pm=r\pm2\sqrt{t_j},
  \]
  and split $[0,1]$ at those points if $q_{\pm}\in [0,1]$. The Gaussian
  still equals $e^{-1}$ at $q_\pm$, so the outer intervals with the rapid decay kernel also need
  to be resolved. A simple choice is to add the points
  $r\pm2^k\sqrt{t_j}$, $k=2,3,\ldots$, that lie in $(0,1)$.
  We stop adding points when the two candidate points enclose $[0,1]$.
  Together with $q_\pm$, these produce short intervals near the peak
  and progressively wider intervals farther away. We shall sort all the above
  points together with $0$ and $1$ and apply the
  $m$-point Gauss--Legendre rule on every subinterval.
  For $r>1$, we also need to resolve the endpoint scale
  $\min\{\sqrt{t_j},t_j/(r-1)\}$ near $q=1$.
\end{remark}

\begin{remark}[stable evaluation of the scaled Bessel function]
  \label{rem:tilde-I-0}
  According to \cite[Eq.~10.32.1]{NISTDLMF}, the integral representation of $\widetilde{I}_0(\eta)$ is given by
  \begin{equation}\label{eq:scaled-i0-integral}
    \widetilde I_0(\eta)
    =\frac1\pi\int_0^\pi e^{-\eta(1-\cos\theta)}\dd\theta
    =\frac1\pi\int_0^\pi e^{-2\eta\sin^2(\theta/2)}\dd\theta.
  \end{equation}
  The last form avoids cancellation in $1-\cos\theta$ near zero and
  contains only nonpositive exponential arguments. In particular,
  $\widetilde I_0(0)=1$ and $0<\widetilde I_0(\eta)\le1$.
  In computation, one may use a routine for the scaled Bessel function
  directly; forming $I_0(\eta)$ first can overflow for large $\eta$.
  Alternatively, for large $\eta$, we use the following asymptotic expansion
  based on
  \cite[Eqs.~10.17.1 and 10.40.1]{NISTDLMF}
  \begin{equation}\label{eq:scaled-i0-asymptotic}
    \begin{aligned}
      \widetilde I_0(\eta)
                & \sim\frac1{\sqrt{2\pi\eta}}\sum_{k=0}^\infty a_k(\eta),
                &                                                         & \eta\to\infty, \\
      a_0(\eta) & =1,\qquad
      a_k(\eta)=a_{k-1}(\eta)\frac{(2k-1)^2}{8k\eta},
                &                                                         & k\ge1.
    \end{aligned}
  \end{equation}
  Whence, with working-precision epsilon $\epsilon_{\mathrm{work}}$, we
  compute sums $S_k=\sum_{i=0}^k a_i(\eta)$ and
  stop when $a_k(\eta)\le(\epsilon_{\mathrm{work}}/4)S_k$.
  For double-precision evaluation, the GNU Scientific Library
  (GSL)~\cite{galassi2009gnu} provides the scaled Bessel function
  routine \texttt{gsl\_sf\_bessel\_I0\_scaled\_e}.
\end{remark}

\subsection{Sinc error estimates for smooth solutions}
The next proposition shows the pointwise error for the sinc approximation of $f_n$ in terms of the integral form $c_s\int_{-\infty}^\infty g(y;r)\, dy$ provided that $n\ge 2$.

\begin{proposition}[Sinc quadrature error]\label{prop:2d-sinc}
  Fix $d\in\{2,3\}$, $n\ge2$, $\kappa>0$, $0<s<1$, and
  $0<a<\pi/2$. For $0<l<1$, let $Q_l f_n$ be the sinc approximation given by \eqref{eq:2d-sinc}. Then there holds that
  \begin{equation}\label{eq:2d-error}
    \norm{f_n-Q_lf_n}_{L^\infty(\R^d)}
    \le C
    \bigl(e^{-2\pi a/l}+e^{-(1-s)N^-l}+e^{-sN^+l}\bigr),
  \end{equation}
  where the constant $C$ is independent of $l$, $N^-$, and $N^+$.
\end{proposition}

\begin{proof}
  We first establish analyticity of the complex extension of $g(y;r)$.
  We write $z=\xi+i\eta$ with $|\eta|<\pi/2$, and set
  $t=e^z=\rho e^{i\eta}$, where $\rho=e^\xi=|t|$.
  Then $\operatorname{Re}t=\rho\cos\eta>0$.
  The complex heat kernel, with the
  principal branch used for $t^{-d/2}$, is
  \[
    K_t(w)=(4\pi t)^{-d/2}e^{-|w|^2/(4t)},\qquad w\in\R^d.
  \]
  For each fixed $w$, this kernel is analytic in $t$ for
  $\operatorname{Re}t>0$. On every compact subset of this half-plane,
  the kernel and its $t$-derivative have a common integrable bound
  in $w$. Since $u_n$ is bounded, differentiation under the heat
  integral shows that $P_tu_n$ is analytic there. The substitution
  $t=e^z$ therefore makes $g(z;r)$ in \eqref{eq:2d-g} analytic
  throughout $|\operatorname{Im}z|<\pi/2$.

  We now restrict to $|\eta|\le a$ to obtain uniform bounds.
  Since $|t^{-d/2}|=\rho^{-d/2}$ and
  $\operatorname{Re}(1/t)=\cos\eta/\rho$, we write
  \[
    |K_t(w)|=(4\pi\rho)^{-d/2}
    \exp\!\left(-\frac{\cos\eta}{4\rho}|w|^2\right).
  \]
  Noting that $\cos\eta>0$, the real Gaussian integral shows that
  \[
    \begin{aligned}
      \norm{K_t}_{L^1(\R^d)}
       & =(4\pi\rho)^{-d/2}\int_{\R^d}
      e^{-\cos\eta\,|w|^2/(4\rho)}\dd w \\
       & =(4\pi\rho)^{-d/2}
      \left(\frac{4\pi\rho}{\cos\eta}\right)^{d/2}
      =(\cos\eta)^{-d/2}.
    \end{aligned}
  \]
  For any $v\in L^\infty(\R^d)$, the convolution representation
  $P_tv=K_t*v$ therefore implies that
  \[
    |(P_tv)(x)|\le\int_{\R^d}|K_t(x-y)|\,|v(y)|\dd y
    \le(\cos\eta)^{-d/2}\norm{v}_{L^\infty(\R^d)}.
  \]
  Taking the essential supremum over $x$ and using
  $\cos\eta\ge\cos a>0$ yields
  \begin{equation}\label{eq:P-t-bound}
    \norm{P_t}_{L^\infty(\R^d)\to L^\infty(\R^d)}
    \le(\cos(\arg t))^{-d/2}\le(\sec a)^{d/2}.
  \end{equation}
  We next estimate the difference $u_n-e^{-\kappa^2t}P_tu_n$
  appearing in \eqref{eq:2d-g}. Since $u_n\in W^{2,\infty}(\R^d)$,
  its weak Laplacian is bounded. Differentiating the Gaussian kernel
  and integrating by parts gives
  $\partial_\theta P_{\theta t}u_n=tP_{\theta t}\Delta u_n$
  for $\theta\in (0,1)$. Hence
  \[
    \frac{\dd}{\dd\theta}
    \bigl(e^{-\kappa^2\theta t}P_{\theta t}u_n\bigr)
    =-t e^{-\kappa^2\theta t}P_{\theta t}
    \bigl(\kappa^2u_n-\Delta u_n\bigr).
  \]
  Integrating from $\theta=\varepsilon$ to $1$ and letting
  $\varepsilon\downarrow0$ implies that
  \[
    u_n-e^{-\kappa^2t}P_tu_n
    =t\int_0^1 e^{-\kappa^2\theta t}P_{\theta t}
    \bigl(\kappa^2u_n-\Delta u_n\bigr)\dd\theta.
  \]
  The endpoint limit follows from the uniform continuity of $u_n$.
  For $0<\theta\le1$, we have $\arg(\theta t)=\arg t$ and
  $|e^{-\kappa^2\theta t}|\le1$, so the preceding heat-operator bound \eqref{eq:P-t-bound}
  also applies to the above integrand.
  Using the integral identity for $0<|t|<1$ and the triangle
  inequality for $|t|\ge1$, we obtain
  \[
    \norm{u_n-e^{-\kappa^2t}P_tu_n}_{L^\infty(\R^d)}
    \le
    \begin{cases}
      |t|(\sec a)^{d/2}\norm{\kappa^2u_n-\Delta u_n}_{L^\infty(\R^d)},
       & 0<|t|<1, \\
      (1+(\sec a)^{d/2})\norm{u_n}_{L^\infty(\R^d)},
       & |t|\ge1.
    \end{cases}
  \]
  Since $|t|=e^{\operatorname{Re}z}$,
  $|e^{-sz}|=e^{-s\operatorname{Re}z}$, the preceding estimate in \eqref{eq:2d-g} shows that for $|\operatorname{Im}z|\le a$,
  \begin{equation}\label{ineq:decay}
    \norm{g(z;\cdot)}_{L^\infty(\R^d)}\le C
    \begin{cases}
      e^{(1-s)\operatorname{Re}z}, & \operatorname{Re}z\le0, \\
      e^{-s\operatorname{Re}z},    & \operatorname{Re}z>0.
    \end{cases}
  \end{equation}
  In particular, for every $|b|\le a$,
  \[
    \int_{\R}\norm{g(x+ib;\cdot)}_{L^\infty(\R^d)}\dd x
    \le C\left(\frac{1}{1-s}+\frac{1}{s}\right).
  \]
  Now we are able to invoke Theorem~5.1 in \cite{TrefethenWeideman2014} (see also \cite[Theorem~2.20]{lund1992sinc}) to get the following error estimate
  \[
    \bigg| \int_{-\infty}^{\infty} g(y;r) \dd y - l\sum_{j = -\infty}^\infty g(lj ;r) \bigg |
    \le \frac{C}{e^{2\pi a/l} - 1} \le Ce^{-2\pi a/l} .
  \]
  By the triangle inequality, it remains to bound the two tails in
  \eqref{eq:2d-error}:
  \[
    l\sum_{j = -\infty}^{-N^--1}|g(lj;r)|
    +l\sum_{j = N^++1}^{\infty}|g(lj;r)|.
  \]
  Applying the decay estimate \eqref{ineq:decay} and summing the
  geometric series yields the remaining terms in
  \eqref{eq:2d-error}. The proof is complete.
\end{proof}

\begin{remark}[a balanced scheme]
  \label{rem:sinc-truncation}
  For $n\ge2$, to balance the three terms on the right-hand side of \eqref{eq:2d-error}, we set
  \begin{equation}\label{eq:2d-balanced-a}
    N^-=\left\lceil\frac{2\pi a}{(1-s)l^2}\right\rceil,\qquad
    N^+=\left\lceil\frac{2\pi a}{sl^2}\right\rceil.
  \end{equation}
  The resulting error is $O(e^{-2\pi a/l})$ in both two and three dimensions.
\end{remark}

\subsection{Sinc error estimates for \texorpdfstring{$n=1$}{n=1}}
\label{rem:n1-sinc}
We note that $u_1(x)=(1-|x|^2)_+$ is globally Lipschitz,
but its gradient jumps across $\partial B(0,1)$, so
$u_1\notin W^{2,\infty}(\R^d)$ and we cannot directly apply the above argument to obtain the error estimate for the sinc approximation of $f_1$, though we can still compute $f_1$ with $Q_l f_1$. In fact, for $0<|t|\le1$ and $|\arg t|\le a$, the identity
$\int_{\R^d}K_t(w)\dd w=1$ gives, for every $x\in\R^d$,
\[
  \begin{aligned}
    |u_1(x)-(P_tu_1)(x)|
     & =\left|\int_{\R^d}K_t(w)
    [u_1(x)-u_1(x-w)]\dd w\right|                     \\
     & \le\int_{\R^d}|K_t(w)|\,|u_1(x)-u_1(x-w)|\dd w \\
     & \le2\int_{\R^d}|K_t(w)|\,|w|\dd w.
  \end{aligned}
\]
Here for the last step we used the fact $|u_1(x-w)-u_1(x)|\le2|w|$.
Moreover, $\norm{u_1}_{L^\infty(\R^d)}=1$,
$|e^{-\kappa^2t}|\le1$, and
$|1-e^{-\kappa^2t}|=
  |\kappa^2t\int_0^1e^{-\kappa^2\theta t}\dd\theta|
  \le\kappa^2|t|$ since $\operatorname{Re}t>0$.
Taking the supremum over $x$ and using the triangle inequality, we obtain
\[
  \begin{aligned}
    \norm{u_1-e^{-\kappa^2t}P_tu_1}_{L^\infty(\R^d)}
     & \le |1-e^{-\kappa^2t}|\norm{u_1}_{L^\infty(\R^d)}
    +|e^{-\kappa^2t}|\norm{u_1-P_tu_1}_{L^\infty(\R^d)}  \\
     & \le\kappa^2|t|+2\int_{\R^d}|K_t(w)|\,|w|\dd w     \\
     & =\kappa^2|t|+
    \frac{4\Gamma((d+1)/2)}{\Gamma(d/2)}
    \frac{|t|^{1/2}}{[\cos(\arg t)]^{(d+1)/2}}           \\
     & \le C|t|^{1/2}.
  \end{aligned}
\]
The middle equality follows from polar coordinates and the Gaussian moment
$\int_0^\infty r^d e^{-\alpha r^2}\dd r
  =\Gamma((d+1)/2)/(2\alpha^{(d+1)/2})$ for $\alpha>0$.
The last inequality uses $\cos(\arg t)\ge\cos a$ and
$|t|\le|t|^{1/2}$.
Consequently, for $0<s<1/2$, the proof of
Proposition~\ref{prop:2d-sinc} yields
\begin{equation}\label{eq:n1-sinc-error}
  \norm{f_1-Q_lf_1}_{L^\infty(\R^d)}
  \le C
  \bigl(e^{-2\pi a/l}+e^{-(1/2-s)N^-l}+e^{-sN^+l}\bigr),
\end{equation}
where the constant $C$ is
independent of $l$, $N^-$, and $N^+$. The small $t$ decay exponent
is now $1/2-s$.

For $s\ge1/2$, $f_1$ is unbounded near the support boundary, so
the global $L^\infty$ estimate does not apply. Instead, fix an interior
set $D_\delta=\{x:|x|\le1-\delta\}$, $0<\delta<1$.
We make the dependence on $\delta$ explicit below. Set
$\rho=|t|$, $b=\cos a>0$, and $c_a=b/8$, with
$0<\rho\le1$ and $|\arg t|\le a$.
We write $u_1=p+h$, where $p(x)=1-|x|^2$ and
$h(x)=(|x|^2-1)_+$. Their Gaussian convolutions are well defined
despite their quadratic growth. For $x\in D_\delta$, the triangle
inequality yields
\[
  0\le h(x-w)\le(2|w|+|w|^2)\mathbf1_{\{|w|\ge\delta\}}.
\]
Indeed, $|x-w|<1$ when $|w|<\delta$, and
$|x-w|\le1+|w|$ otherwise. Hence, we bound the Gaussian kernel with
\[
  \begin{aligned}
    |(P_th)(x)|
     & \le(4\pi\rho)^{-d/2}\int_{|w|\ge\delta}
    (2|w|+|w|^2)e^{-b|w|^2/(4\rho)}\dd w          \\
     & \le e^{-c_a\delta^2/\rho}(4\pi\rho)^{-d/2}
    \int_{\R^d}(2|w|+|w|^2)e^{-b|w|^2/(8\rho)}\dd w.
  \end{aligned}
\]
For the second step, we split the exponential into two factors
$e^{-b|w|^2/(8\rho)}$ and bound one by
$e^{-b\delta^2/(8\rho)}$ on $|w|\ge\delta$.
Polar coordinates provide the first and second moments explicitly:
\[
  \begin{aligned}
     & (4\pi\rho)^{-d/2}\int_{\R^d}|w|^k
    e^{-b|w|^2/(8\rho)}\dd w             \\
     & \qquad=\left(\frac2b\right)^{d/2}
    \left(\frac{8\rho}{b}\right)^{k/2}
    \frac{\Gamma((d+k)/2)}{\Gamma(d/2)},\qquad k=1,2.
  \end{aligned}
\]
Substituting these moments and using $\rho\le1$ therefore gives
\[
  \norm{P_th}_{L^\infty(D_\delta)}
  \le C(\rho^{1/2}+\rho)e^{-c_a\delta^2/\rho}
  \le C\rho^{1/2}e^{-c_a\delta^2/\rho}.
\]
Since $P_tp=p-2dt$ and $p=u_1$ on $D_\delta$, we have there
\[
  u_1-e^{-\kappa^2t}P_tu_1
  =(1-e^{-\kappa^2t})u_1+2dt\,e^{-\kappa^2t}
  -e^{-\kappa^2t}P_th.
\]
Applying the preceding bounds on $|1-e^{-\kappa^2t}|$ and
$|e^{-\kappa^2t}|$ yields
\[
  \norm{u_1-e^{-\kappa^2t}P_tu_1}_{L^\infty(D_\delta)}
  \le(\kappa^2+2d)\rho
  +C\rho^{1/2}e^{-c_a\delta^2/\rho}.
\]
Finally, setting $q=\delta/\sqrt\rho$ and using
$\max_{q\ge0}q e^{-c_aq^2}=(2e c_a)^{-1/2}$, we obtain
\[
  \rho^{1/2}e^{-c_a\delta^2/\rho}
  =\frac{\rho}{\delta}q e^{-c_aq^2}
  \le\frac{\rho}{\delta\sqrt{2e c_a}}.
\]
Together with $\delta<1$, this proves
\[
  \norm{u_1-e^{-\kappa^2t}P_tu_1}_{L^\infty(D_\delta)}
  \le C\frac{|t|}{\delta}.
\]
All constants in these heat estimates are independent of $t$ and
$\delta$. Thus \eqref{eq:2d-error} remains valid for $n=1$ and every
$0<s<1$ with $L^\infty(\R^d)$ replaced by $L^\infty(D_\delta)$
and with a constant bounded by $C/\delta$.

\subsection{Total approximation error}
\label{subsec:total-error}
Recalling the numerical scheme \eqref{eq:rhs-sinc-gauss}, for each sinc node $t_j=e^{jl}$, let
$w_j=u_n-e^{-\kappa^2t_j}P_{t_j}u_n$ and let $\widetilde w_j$
denote its numerical approximation obtained using the Gaussian
quadrature in \eqref{eq:radial-gauss} or the polynomial
replacement in Remark~\ref{rem:small-time-evaluation}, where applicable.
Suppose that
$\norm{w_j-\widetilde w_j}_{L^\infty(D)}\le\varepsilon_j$
on an evaluation region $D\subset\R^d$. Then the sinc formula
\eqref{eq:2d-sinc} and the triangle inequality yield
\begin{equation}\label{eq:2d-inner-error}
  \norm{f_n-\widetilde Q_{l,m}f_n}_{L^\infty(D)}
  \le\norm{f_n-Q_lf_n}_{L^\infty(D)}
  +c_s l\sum_{j=-N^-}^{N^+}\varepsilon_je^{-sjl}.
\end{equation}
For $n\ge2$, the first term on the right-hand side above is bounded by the global estimate in
Proposition~\ref{prop:2d-sinc}; for $n=1$ and $D=D_\delta$, we use the
interior estimate in Section~\ref{rem:n1-sinc}.
We note that \eqref{eq:2d-inner-error} is a conditional error-propagation estimate, namely,
bounds on the inner quadrature and floating-point errors must be analyzed separately.
In particular, for nodes evaluated by Gaussian quadrature
on $D$, if
$\norm{P_{t_j}u_n-\mathcal H_{j,m}^{(d)}}_{L^\infty(D)}\le E_j$
and the roundoff error in evaluating
$u_n-e^{-\kappa^2t_j}\mathcal H_{j,m}^{(d)}$ is bounded by
$\rho_j$ in the same norm, we may take
$\varepsilon_j=e^{-\kappa^2t_j}E_j+\rho_j$.
For small $t_j$, the partition in Remark~\ref{rem:partition} resolves the
Gaussian peak, while the polynomial replacement in
Remark~\ref{rem:small-time-evaluation} avoids cancellation in the
increment. Its error must also be included in $\varepsilon_j$.
For $n=2$, $r<1$, and
$t_0(r)\le\min\{10^{-3},(1-r)^2/480\}$, \eqref{eq:small-t-replacement-bound}
and a geometric-series bound shows the following error contribution
\[
  \begin{aligned}
     & c_s l\sum_{\substack{-N^-\le j\le N^+ \\ t_j<t_0(r)}}
    t_j^{-s}|w(t_j,r)-w_c(t_j,r)|            \\
     & \qquad\le c_s C_de^{-60}l\!
    \sum_{\substack{-N^-\le j\le N^+         \\ t_j<t_0(r)}}t_j^{1-s}\\
     & \qquad\le c_s C_de^{-60}
    \frac{l\,t_0(r)^{1-s}}{1-e^{-(1-s)l}}.
  \end{aligned}
\]
This controls the absolute replacement error at $r$ and the remaining quadrature and roundoff contributions require separate estimates.

\subsection{An alternative approach by decomposition}
\label{subsec:reference-scheme}
Remark~\ref{rem:small-time-evaluation} notes that extra work is needed to deal with
the cancellation issue when $r$ is very close to the boundary $r=1$. Here we present an alternative scheme
by rewriting the right-hand side function $f_n$ as
\[
  f_n = (\kappa^2-\Delta)^s u_n = (-\Delta)^s u_n + [(\kappa^2-\Delta)^s - (-\Delta)^s] u_n ,
\]
where $(-\Delta)^s$ is the integral fractional Laplacian with the Fourier symbol $|\xi|^{2s}$. Let
$b_n(r) = (-\Delta)^s u_n(r)$. The formulas in \cite{Dyda2012,DydaKuznetsovKwasnicki2017} give
\begin{equation}\label{eq:reference-integral}
  b_n(r)=
  \begin{cases}
    \begin{aligned}
       & \frac{4^s\Gamma(n+1)\Gamma(s+d/2)}
      {\Gamma(d/2)\Gamma(n+1-s)}                \\
       & \quad\times{}_2F_1(s+d/2,s-n;d/2;r^2),
    \end{aligned}        & 0\le r<1,        \\[10pt]
    \begin{aligned}
       & -\frac{s4^s\Gamma(s+d/2)\Gamma(n+1)}
      {\Gamma(1-s)\Gamma(n+1+d/2)}r^{-d-2s}            \\
       & \quad\times{}_2F_1(s+d/2,s+1;n+1+d/2;r^{-2}),
    \end{aligned} & r>1.
  \end{cases}
\end{equation}
At $r=1$, we use the continuous limit when $n>2s$:
\[
  b_n(1)=-\frac{s4^s\Gamma(s+d/2)\Gamma(n+1)\Gamma(n-2s)}
  {\Gamma(1-s)\Gamma(n+1-s)\Gamma(n+d/2-s)}.
\]
This includes all $n\ge2$ and also $n=1$ when $s<1/2$.
When $n=1$ and $s\ge1/2$, the boundary value is not finite;
the scheme is then evaluated only at $r\ne1$.
For the term $R_n:= [(\kappa^2-\Delta)^s - (-\Delta)^s] u_n$, we apply the semigroup formula to $(-\Delta)^s u_n$
and combine the result with \eqref{eq:2d-subordination} to obtain
\begin{equation}\label{eq:reference-decomposition}
  R_{n}(r)=c_s\int_0^\infty t^{-s}
  (1-e^{-\kappa^2t})(P_tu_n)(r)\frac{\dd t}{t} .
\end{equation}

We now apply sinc quadrature directly to the integral $R_n$.
Setting $t=e^y$, we define
\begin{equation}\label{eq:shift-sinc-integrand}
  h_\kappa(y;r)=e^{-sy}(1-e^{-\kappa^2e^y})(P_{e^y}u_n)(r),
  \qquad
  R_{n}(r)=c_s\int_{\R}h_\kappa(y;r)\dd y.
\end{equation}
For $l>0$, $t_j=e^{jl}$, and nonnegative integers
$N^-,N^+$, the sinc approximation reads
\[
  R_{n}^{\,l}(r)=c_s l
  \sum_{j=-N^-}^{N^+}t_j^{-s}
  (1-e^{-\kappa^2t_j})(P_{t_j}u_n)(r).
\]
Replacing $P_{t_j}u_n$ with the approximation $\mathcal H_{j,m}^{(d)}$ in \eqref{eq:radial-gauss} leads to the numerical scheme
\begin{equation}\label{eq:reference-discrete}
  \widetilde Q_{l,m}^{\,\mathrm{split}}(r) u_n
  =b_n(r)+c_s l\sum_{j=-N^-}^{N^+}t_j^{-s}
  \bigl[-\operatorname{expm1}(-\kappa^2t_j)\bigr]
  \mathcal H_{j,m}^{(d)}(r).
\end{equation}
We use the strategies in Remarks~\ref{rem:partition} and \ref{rem:tilde-I-0} to compute $\mathcal H_{j,m}^{(d)}(r)$.
Evaluating $1-e^{-\kappa^2t_j}$ with \texttt{expm1} avoids
cancellation for small $t_j$ (cf. Remark~\ref{rem:small-time-evaluation}).

The following proposition gives a uniform error estimate for
the outer sinc approximation $R_n^{\,l}$.

\begin{proposition}[Outer sinc error for the correction]
  \label{prop:correction-sinc}
  Let $d\in\{2,3\}$, $n\ge1$, $\kappa>0$, $0<s<1$, and
  $0<a<\pi/2$. For $0<l<1$ and nonnegative integers $N^-,N^+$,
  the correction $R_n$ and its sinc approximation $R_n^{\,l}$
  defined above satisfy
  \begin{equation}\label{eq:shift-sinc-error}
    \begin{aligned}
      \norm{R_n-R_n^{\,l}}_{L^\infty(\R^d)}
       & \le C\bigl(e^{-2\pi a/l}+e^{-(1-s)N^-l} \\
       & \qquad{}+e^{-(s+d/2)N^+l}\bigr),
    \end{aligned}
  \end{equation}
  where $C$ depends on $a,d,s,\kappa$, and $u_n$, but is
  independent of $l,N^-,N^+$.
\end{proposition}

\begin{proof}
  The argument in the proof of
  Proposition~\ref{prop:2d-sinc} shows that
  $h_\kappa(z;r)$ is analytic for
  $|\operatorname{Im}z|<\pi/2$.
  Set $t=e^z$.
  For $|\arg t|\le a$, we have
  $|1-e^{-\kappa^2t}|\le\min\{\kappa^2|t|,2\}$ and
  \[
    \norm{P_tu_n}_{L^\infty(\R^d)}
    \le\min\left\{(\sec a)^{d/2}\norm{u_n}_{L^\infty(\R^d)},
    (4\pi|t|)^{-d/2}\norm{u_n}_{L^1(\R^d)}\right\}.
  \]
  Here the first bound comes from \eqref{eq:P-t-bound}, while
  the second bound follows directly from
  $|K_t(w)|\le(4\pi|t|)^{-d/2}$.
  Note that these bounds and the analyticity argument
  require only $u_n\in L^1(\R^d)\cap L^\infty(\R^d)$, so they
  also apply to $n=1$ without a $W^{2,\infty}$ assumption.
  Consequently, for $|\operatorname{Im}z|\le a$,
  \begin{equation}\label{eq:shift-sinc-decay}
    \norm{h_\kappa(z;\cdot)}_{L^\infty(\R^d)}\le C
    \begin{cases}
      e^{(1-s)\operatorname{Re}z},    & \operatorname{Re}z\le0, \\
      e^{-(s+d/2)\operatorname{Re}z}, & \operatorname{Re}z>0.
    \end{cases}
  \end{equation}
  In particular, the correction integral converges
  absolutely and uniformly in $r$, and $R_n$ is bounded. Moreover,
  \[
    M:=\sup_{|b|\le a}\int_{\R}
    \norm{h_\kappa(y+ib;\cdot)}_{L^\infty(\R^d)}\dd y
    \le C\left(\frac{1}{1-s}+\frac{1}{s+d/2}\right)<\infty.
  \]
  Applying
  \cite[Theorem~5.1]{TrefethenWeideman2014}
  for each $r$ bounds the infinite sinc error
  uniformly by $2c_sM/(e^{2\pi a/l}-1)\le Ce^{-2\pi a/l}$.
  For either $\beta=1-s$ or $\beta=s+d/2$, the corresponding omitted tail satisfies
  \[
    l\sum_{j=N+1}^{\infty}e^{-\beta jl}
    =\frac{l\,e^{-\beta Nl}}{e^{\beta l}-1}
    \le\frac{1}{\beta}e^{-\beta Nl}.
  \]
  Combining the infinite sinc error with the two
  tail bounds proves \eqref{eq:shift-sinc-error}.
  The argument uses only the $L^1$ and $L^\infty$ bounds on $u_n$,
  so the same estimate also holds when $u_n$ is replaced by any
  $u\in L^1(\R^d)\cap L^\infty(\R^d)$.
\end{proof}

As in Remark~\ref{rem:sinc-truncation}, a balanced choice of $N^\pm$ is
\begin{equation}\label{eq:shift-sinc-balanced}
  N^-=\left\lceil\frac{2\pi a}{(1-s)l^2}\right\rceil,
  \qquad
  N^+=\left\lceil\frac{2\pi a}{(s+d/2)l^2}\right\rceil,
\end{equation}
which gives an outer quadrature error $O(e^{-2\pi a/l})$.
So the faster decay $e^{-(s+d/2)y}$ as $y\to+\infty$ allows fewer positive sinc
nodes than the choice in \eqref{eq:2d-balanced-a}.
On the other hand, if the approximation error of $\mathcal H_{j,m}^{(d)}(r)$ is $E_j$
in $L^\infty$, its contribution to the error in
\eqref{eq:reference-discrete} is bounded by
\[
  c_s l\sum_{j=-N^-}^{N^+}
  t_j^{-s}(1-e^{-\kappa^2t_j})E_j
  \le c_s l\sum_{j=-N^-}^{N^+}
  t_j^{-s}\min\{\kappa^2t_j,1\}E_j.
\]
Thus, bounds on $E_j$ propagate to the forcing error as in
Section~\ref{subsec:total-error}.

\section{Numerical illustration}\label{sec:numerics}

In this section, we test the forcing evaluation developed in
Sections~\ref{sec:one-dimensional} and \ref{sec:two-dimensional} and use the finite element method of
\cite{BonitoLeiPasciak2019Integral} to assess the one-, two-, and
three-dimensional benchmarks. The weak formulation of \eqref{eq:intro-problem} reads: find
the solution $u$ in the energy space
\[
  \widetilde H^s(\Omega) := \{v \in L^2(\Omega) : \widetilde v \in H^s(\R^d)\}
\]
so that
\begin{equation}\label{eq:weak-problem}
  (L_\kappa^{s/2}\widetilde u,L_\kappa^{s/2}\widetilde v)_{\R^d}
  =(f,v)_\Omega,
  \quad\text{for all }v\in\widetilde H^s(\Omega).
\end{equation}
Here $\widetilde \cdot$ denotes the zero extension to $\R^d$ and $(\cdot,\cdot)_D$ denotes the $L^2(D)$-inner product.
Theorem~4.1 of \cite{BonitoLeiPasciak2019Integral} implies that the bilinear form in \eqref{eq:weak-problem}
can be written as a Dunford--Taylor integral:
\[
  (L_\kappa^{s/2}\widetilde u,L_\kappa^{s/2}\widetilde v)_{\R^d}
  = \frac{\sin(\pi s)}{\pi}\int_{-\infty}^{\infty}e^{sy}
  \bigl(L_\kappa(e^yI+L_\kappa)^{-1}\widetilde u,v\bigr)_\Omega\dd y ,
\]
where $L_\kappa = \kappa^2-\Delta$.
Now we consider the finite element approximation of \eqref{eq:weak-problem}.
Let $\mathcal T_h$ be a quasi-uniform mesh of $\Omega$ with mesh size
$h>0$, and let $\mathbb V_h(\mathcal T_h)$ be the space of continuous
piecewise linear finite element functions on $\mathcal T_h$ that vanish
on $\partial\Omega$, extended by zero to $\R^d$.
We seek $u_h\in\mathbb V_h(\mathcal T_h)$ satisfying
\begin{equation}\label{eq:discrete-weak}
  a_h(u_h, v_h)
  =(f,v_h)_\Omega,
  \quad\text{for all }v_h\in\mathbb V_h(\mathcal T_h) ,
\end{equation}
where
\[
  a_h(u_h, v_h) = \frac{\sin(\pi s)k_{\mathrm{op}}}{\pi}
  \sum_{j=-M}^{N}e^{sy_j}
  \bigl(L_{\kappa,j}(e^{y_j}I+L_{\kappa,j})^{-1}u_h,v_h\bigr)_\Omega .
\]
The sum on the right-hand side above is the approximation of the outer integral by
a sinc quadrature method
with spacing $k_{\mathrm{op}}$ and $y_j=jk_{\mathrm{op}}$, while
$L_{\kappa,j}$ is the finite element approximation of $L_\kappa$ on a
truncated domain, with homogeneous Dirichlet conditions on its outer
boundary. We refer to \cite{BonitoLeiPasciak2019Integral} for more implementation details.
In the following examples, we set $\kappa=1$ and $s=0.3,0.5,0.7$.
We implement the one-dimensional finite element test in
GNU Octave~\cite{Eaton2025Octave} and use the deal.II library~\cite{Arndt2025DealII}
for the two- and three-dimensional tests.

In what follows, all radial heat evaluations below use the same partition strategy and stable kernel
evaluation. Following Remark~\ref{rem:partition}, for fixed evaluation point $r$ and
sinc quadrature point $t$, we use the points
$r\pm2^k\sqrt t$, $k=1,2,\ldots$, in $(0,1)$ (recalling the integral of the heat kernel in \eqref{eq:2d-scaled-kernel}), together with the
endpoints and $q=r$ when $0<r<1$. For $r>1$, we use additional
subintervals to resolve the scale $\min\{\sqrt t,t/(r-1)\}$ near $q=1$.
We apply an $m$-point Gaussian quadrature rule on each subinterval, using
$v=(q-r)/(2\sqrt t)$ to represent this same partition.

In two dimensions, we evaluate the scaled Bessel function
in Remark~\ref{rem:tilde-I-0} by multiplying the converged positive
power series for $I_0(\eta)$ by $e^{-\eta}$ for $\eta<60$.
For $\eta\ge60$, we use the asymptotic recurrence described in
Remark~\ref{rem:tilde-I-0}. Terms are generated recursively and summed
until the working tolerance is reached.

For the tests with $n=2$, we control cancellation in
$w(t,r)=u_2(r)-e^{-\kappa^2t}(P_tu_2)(r)$ according to
Remark~\ref{rem:small-time-evaluation}.
For $r>1$, we approximate $(P_tu_2)(r)$ by zero whenever $(r-1)^2\ge480t$, since the Gaussian contribution is exponentially small.
The original code for the evaluations of $f_2$ is provided in \cite{Lei2026RSOBenchmark}.

We compare the first direct scheme \eqref{eq:rhs-sinc-gauss} with the second split
scheme \eqref{eq:reference-discrete} for $f_n$, denoting their
approximations by $F^{(1)}_{l,m}$ and $F^{(2)}_{l,m}$, respectively.
Both methods use $m=48$ and 160-bit arithmetic in
Sections~\ref{subsec:rhs-sinc} and \ref{subsec:rhs-accuracy}.
We set $a=1.4$ and choose the balanced truncation indices according to
\eqref{eq:2d-balanced-a} and \eqref{eq:shift-sinc-balanced},
respectively.

Reference values $f_{\mathrm{ref}}(r_i)$ are computed using the split
scheme with $l=0.125$, $m=80$, and 256-bit arithmetic.
Across all 603 radius--exponent combinations considered below, the
maximum relative discrepancy between these values and those computed
with $l=0.15$, $m=64$, and 224-bit arithmetic is
$3.69\times10^{-25}$.
We note that these comparisons provide numerical validation of the reference values;
they do not constitute rigorous error bounds.

\subsection{Test for the sinc approximations}
\label{subsec:rhs-sinc}
\begin{figure}[!htbp]
  \centering

  \begin{tikzpicture}
    \begin{groupplot}[rso axis,width=2.85cm,height=3.5cm,group style={group size=3 by 1,horizontal sep=.8cm},ymode=log,xlabel={$1/l$},xmin=1,xmax=5.1,xtick={1,2,3,4,5},ymin=1e-20,ymax=0.01]
      \nextgroupplot[title={$s=0.3$},ylabel={Maximum relative error},legend to name=rhs_comparison_sinc_legend,legend columns=3,legend style={draw=none,fill=none,column sep=8pt}]
      \addplot+[rsoblue,mark=*] table[x=inv_l,y=direct] {rhs_comparison_sinc_s3.dat};
      \addlegendentry{First scheme}
      \addplot+[rsoorange,mark=square*] table[x=inv_l,y=split] {rhs_comparison_sinc_s3.dat};
      \addlegendentry{Second scheme}
      \addplot+[black,dashed,mark=none] table[x=inv_l,y=guide] {rhs_comparison_sinc_s3.dat};
      \addlegendentry{$e^{-2\pi a/l}$}
      \nextgroupplot[title={$s=0.5$},yticklabels={}]
      \addplot+[rsoblue,mark=*] table[x=inv_l,y=direct] {rhs_comparison_sinc_s5.dat};
      \addplot+[rsoorange,mark=square*] table[x=inv_l,y=split] {rhs_comparison_sinc_s5.dat};
      \addplot+[black,dashed,mark=none] table[x=inv_l,y=guide] {rhs_comparison_sinc_s5.dat};
      \nextgroupplot[title={$s=0.7$},yticklabels={}]
      \addplot+[rsoblue,mark=*] table[x=inv_l,y=direct] {rhs_comparison_sinc_s7.dat};
      \addplot+[rsoorange,mark=square*] table[x=inv_l,y=split] {rhs_comparison_sinc_s7.dat};
      \addplot+[black,dashed,mark=none] table[x=inv_l,y=guide] {rhs_comparison_sinc_s7.dat};
    \end{groupplot}
    \node[anchor=south,yshift=.7cm] at (group c2r1.north) {\pgfplotslegendfromname{rhs_comparison_sinc_legend}};
  \end{tikzpicture}

  \caption{Maximum sampled relative errors of the scheme  \eqref{eq:rhs-sinc-gauss}
    and the scheme \eqref{eq:reference-discrete} for $n=2$ in two dimensions. Both use $m=48$,
    $a=1.4$, and $l=1-0.05j$, $j=1,\ldots,16$, with their respective
    balanced truncation strategies and 160-bit arithmetic.}
  \label{fig:rhs-sinc}
\end{figure}
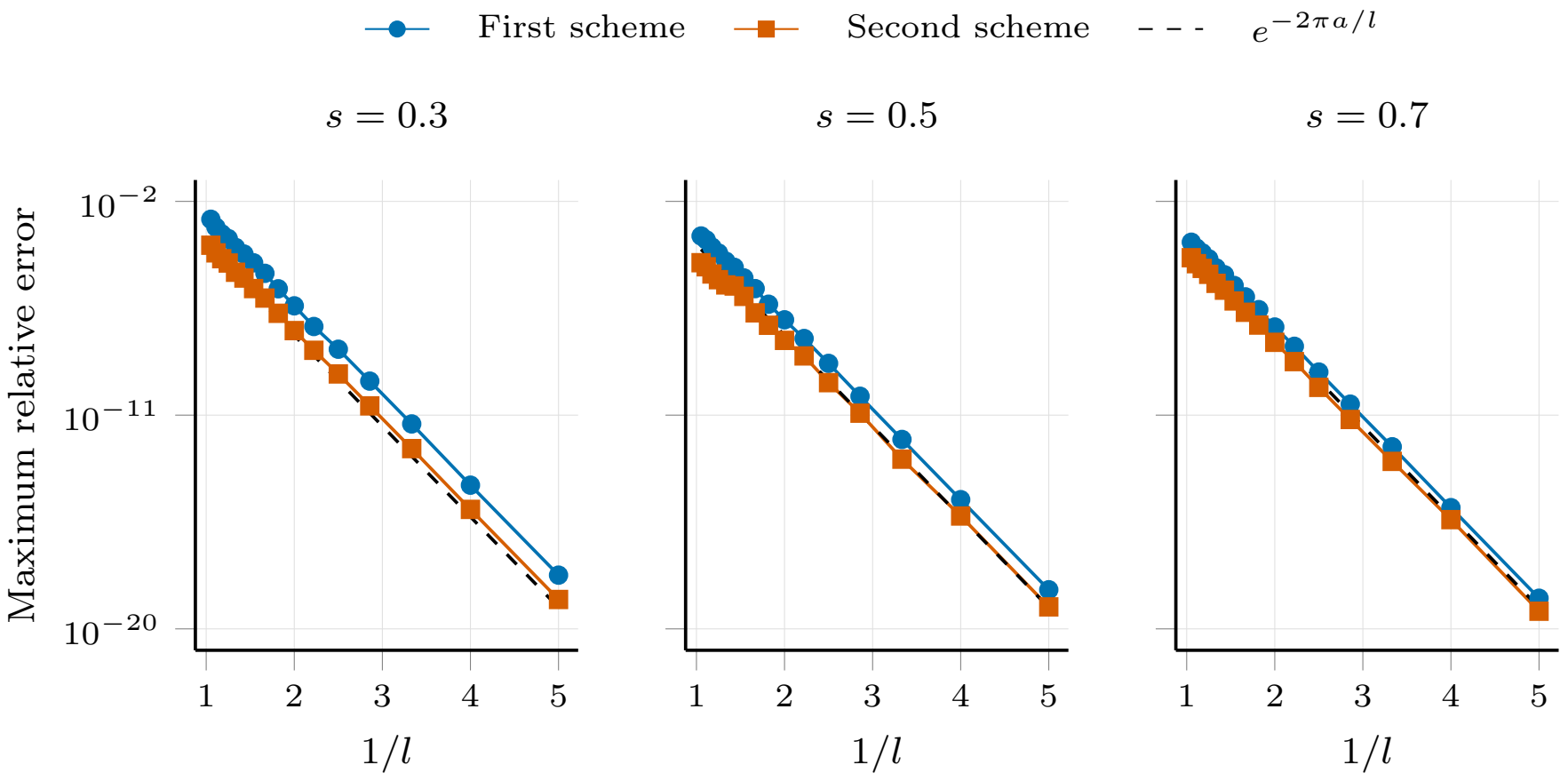

We use $n=2$ and $d=2$ and sample $f_2$ at
$r_i=i/10$, $i=0,\ldots,20$. For each method, we measure the largest
pointwise relative error:
\[
  E_k(l)=\max_{0\le i\le20}
  \frac{|F^{(k)}_{l,48}(r_i)-f_{\mathrm{ref}}(r_i)|}
  {|f_{\mathrm{ref}}(r_i)|},\qquad k=1,2.
\]
We take
$l=1-0.05j$, $j=1,\ldots,16$, so that $l$ decreases from $0.95$ to
$0.20$. Figure~\ref{fig:rhs-sinc} compares the two error curves for
each value of $s$. The dashed curves show the exponential scale
$e^{-2\pi a/l}$ predicted by the two sinc estimates. Both methods exhibit
exponential error decay and the second scheme has smaller error.

\subsection{CPU time at a given relative accuracy}
\label{subsec:rhs-accuracy}
\begin{figure}[!htbp]
  \centering

  \begin{tikzpicture}
    \begin{groupplot}[rso axis,width=2.85cm,height=3.5cm,group style={group size=3 by 1,horizontal sep=.8cm},ymode=log,xlabel={$r$},xmin=0,xmax=2,xtick={0,.5,1,1.5,2},ytick={50,100,200,500,1000,2000},yticklabels={50,100,200,500,1000,2000},ymin=30,ymax=3000]
      \nextgroupplot[title={$s=0.3$},ylabel={CPU time per point (ms)},legend to name=rhs_comparison_cpu_legend,legend columns=3,legend style={draw=none,fill=none,column sep=8pt}]
      \addplot+[rsoblue,mark=none] table[x=r,y=direct_ms] {rhs_comparison_cpu_s3.dat};
      \addlegendentry{First scheme}
      \addplot+[rsoorange,mark=none] table[x=r,y=split_ms] {rhs_comparison_cpu_s3.dat};
      \addlegendentry{Second scheme}
      \nextgroupplot[title={$s=0.5$},yticklabels={}]
      \addplot+[rsoblue,mark=none] table[x=r,y=direct_ms] {rhs_comparison_cpu_s5.dat};
      \addplot+[rsoorange,mark=none] table[x=r,y=split_ms] {rhs_comparison_cpu_s5.dat};
      \nextgroupplot[title={$s=0.7$},yticklabels={}]
      \addplot+[rsoblue,mark=none] table[x=r,y=direct_ms] {rhs_comparison_cpu_s7.dat};
      \addplot+[rsoorange,mark=none] table[x=r,y=split_ms] {rhs_comparison_cpu_s7.dat};
    \end{groupplot}
    \node[anchor=south,yshift=.7cm] at (group c2r1.north) {\pgfplotslegendfromname{rhs_comparison_cpu_legend}};
  \end{tikzpicture}

  \caption{CPU time for evaluating the two-dimensional right-hand side $f_2$.
    Curves
    report the median of three evaluations in 160-bit arithmetic at each
    of 201 sampling points, at the first tested spacing when the
    relative error is below $10^{-15}$.}
  \label{fig:rhs-accuracy}
\end{figure}
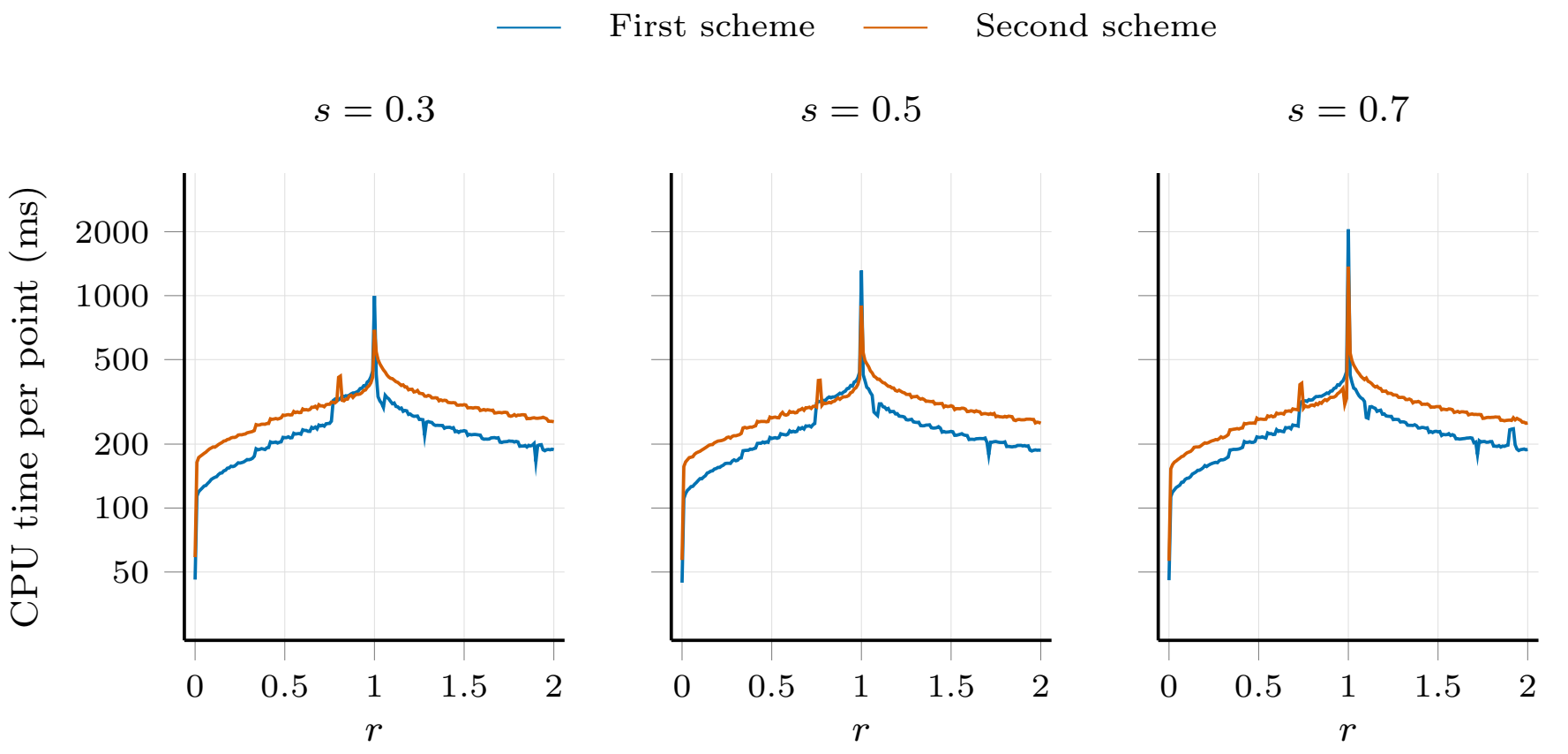

We next compare the cost of reaching relative error
$\epsilon=10^{-15}$ at the finer grid $r_i=i/100$,
$i=0,\ldots,200$. For each radius, exponent, and method, we test the
same ordered sequence $l_j=1-0.05j$, $j=1,\ldots,16$, and select
\[
  j_k^*(r_i)=\min\left\{j:
  \frac{|F^{(k)}_{l_j,48}(r_i)-f_{\mathrm{ref}}(r_i)|}
  {|f_{\mathrm{ref}}(r_i)|}<10^{-15}\right\}.
\]
After identifying $j^*_k(r_i)$, we measure the process CPU
time of one evaluation using the selected parameters on an Apple M3
Max. We report the median of three serial evaluations after one warmup.
Figure~\ref{fig:rhs-accuracy} shows that the first scheme is faster at most
sampled points, while the second has an advantage at some interior points
near the boundary and at $r=1$.

\subsection{FEM convergence tests}

For the finite element tests, define $E_h=\norm{u-u_h}_{L^2(\Omega)}$.
Between two consecutive meshes of sizes $h>h'$, we report the rate
$\log(E_h/E_{h'})/\log(h/h')$.

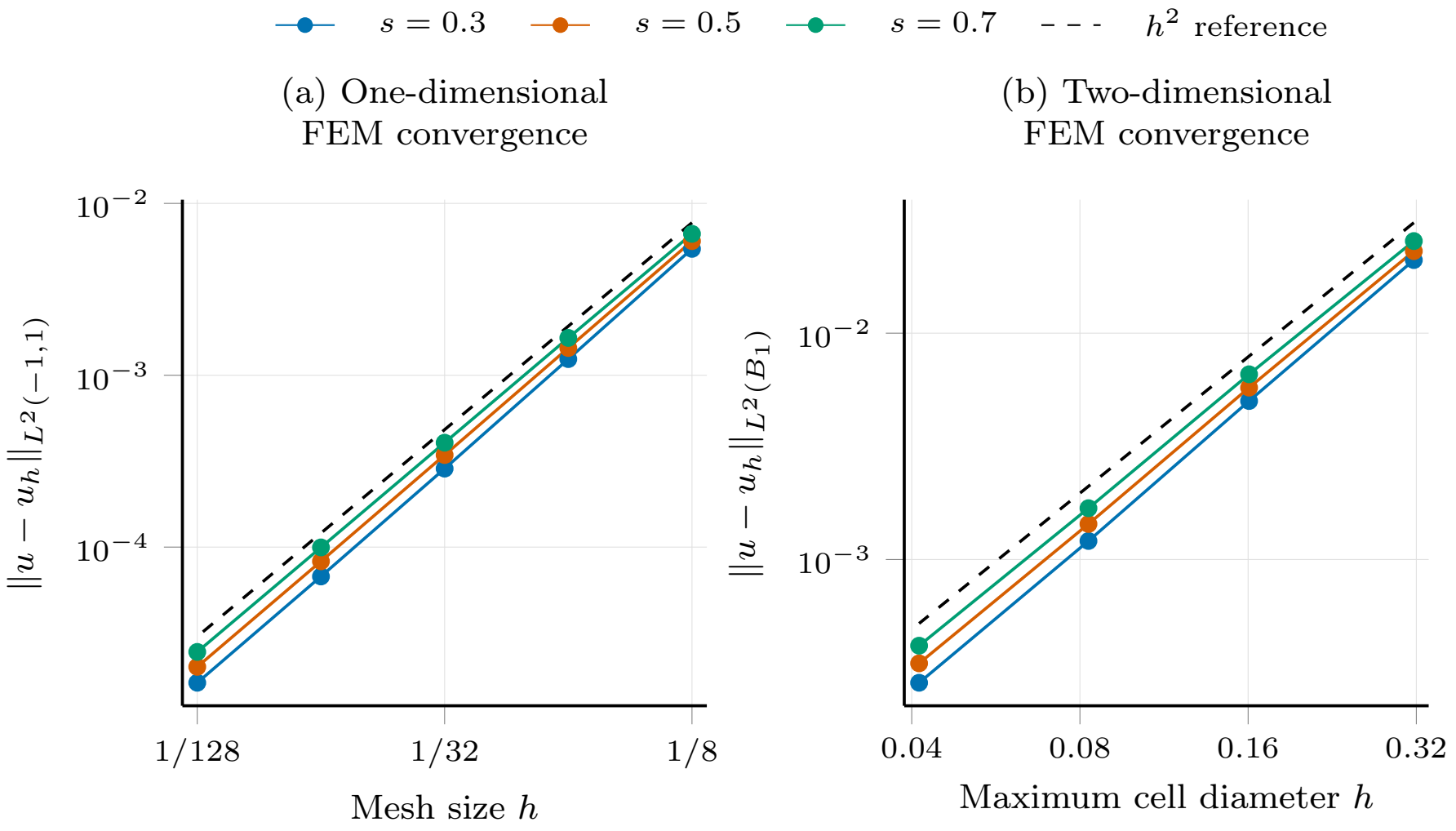
\begin{figure}[!htbp]
  \centering

  \begin{tikzpicture}
    \begin{groupplot}[rso axis,width=4.25cm,height=4.1cm,
        group style={group size=2 by 1,horizontal sep=1.6cm},
        xmode=log,ymode=log]
      \nextgroupplot[title={(a) One-dimensional\\FEM convergence},title style={align=center},xlabel={Mesh size $h$},ylabel={$\|u-u_h\|_{L^2(-1,1)}$},xtick={.0078125,.03125,.125},xticklabels={$1/128$,$1/32$,$1/8$},legend to name=fem12_legend,legend columns=4,legend style={draw=none,fill=none,column sep=8pt}]
      \addplot+[rsoblue,mark=*] table[x=h,y=error] {fem1_s3.dat};
      \addlegendentry{$s=0.3$}
      \addplot+[rsoorange,mark=*] table[x=h,y=error] {fem1_s5.dat};
      \addlegendentry{$s=0.5$}
      \addplot+[rsogreen,mark=*] table[x=h,y=error] {fem1_s7.dat};
      \addlegendentry{$s=0.7$}
      \addplot+[black,dashed,mark=none] table[x=h,y=error] {fem1_reference.dat};
      \addlegendentry{$h^2$ reference}
      \nextgroupplot[title={(b) Two-dimensional\\FEM convergence},title style={align=center},xlabel={Maximum cell diameter $h$},ylabel={$\|u-u_h\|_{L^2(B_1)}$},xtick={.04,.08,.16,.32},xticklabels={$0.04$,$0.08$,$0.16$,$0.32$}]
      \addplot+[rsoblue,mark=*] table[x=h,y=error] {fem2_s3.dat};
      \addplot+[rsoorange,mark=*] table[x=h,y=error] {fem2_s5.dat};
      \addplot+[rsogreen,mark=*] table[x=h,y=error] {fem2_s7.dat};
      \addplot+[black,dashed,mark=none] table[x=h,y=error] {fem2_reference.dat};
    \end{groupplot}
    \node[anchor=south,yshift=1cm] at ($(group c1r1.north)!0.5!(group c2r1.north)$) {\pgfplotslegendfromname{fem12_legend}};
  \end{tikzpicture}

  \caption{FEM solution errors: (a) the one-dimensional test on five uniform interval meshes;
    (b) the two-dimensional test on four disk meshes.
    The dashed line is an $h^2$ reference.}
  \label{fig:fe-2d}
\end{figure}

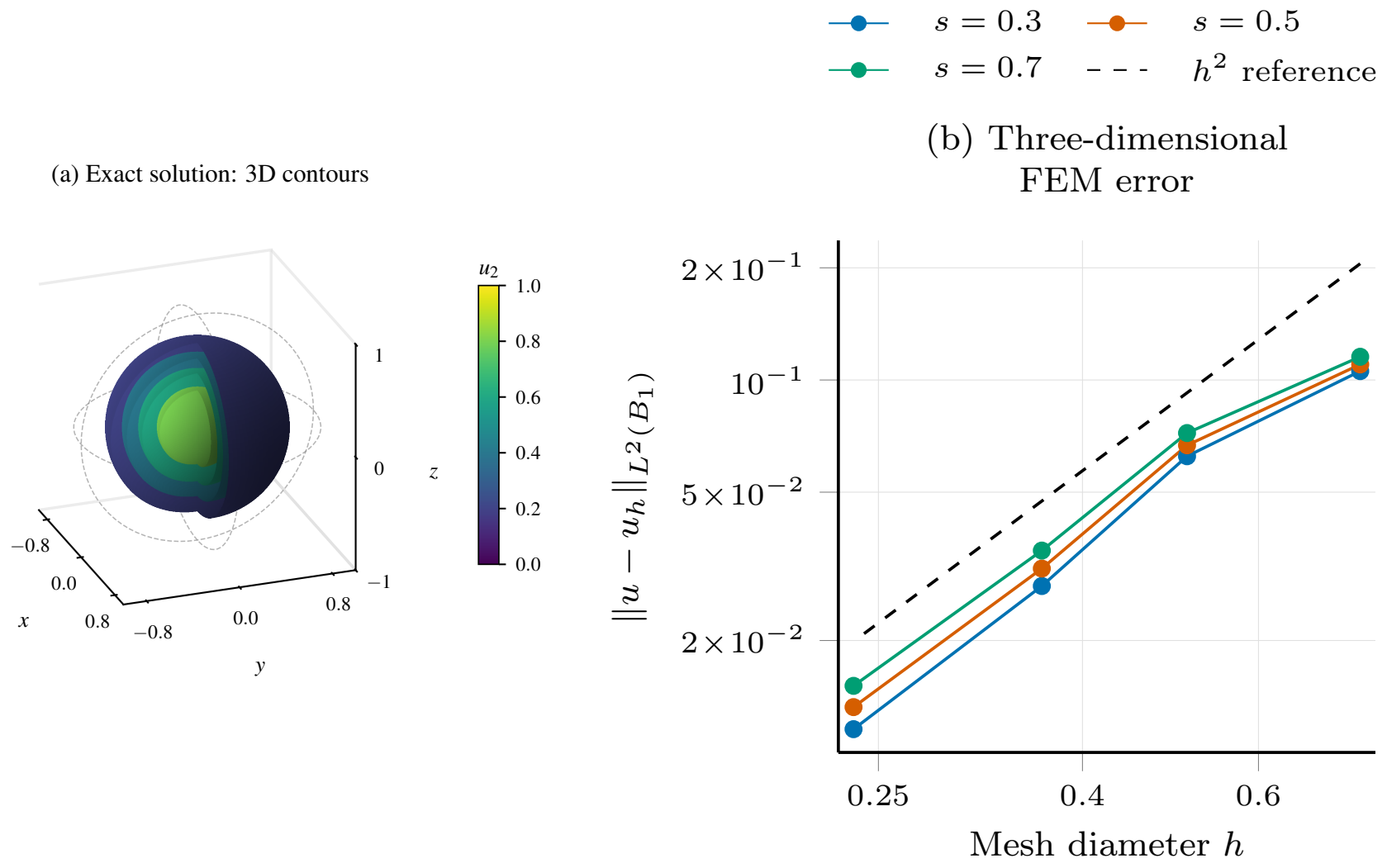
\begin{figure}[!htbp]
  \centering

  \begin{minipage}[c]{.43\linewidth}\centering
    \includegraphics[width=\linewidth]{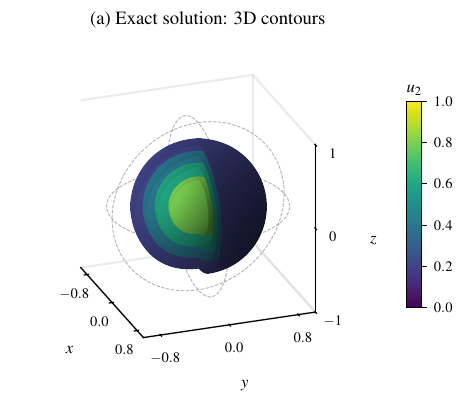}
  \end{minipage}\hfill
  \begin{minipage}[c]{.55\linewidth}\centering
    \begin{tikzpicture}
      \begin{axis}[rso axis,name=fem3axis,width=4.3cm,height=4.1cm,xmode=log,ymode=log,ylabel={$\|u-u_h\|_{L^2(B_1)}$},legend to name=fem3_legend,legend columns=2,legend style={draw=none,fill=none,column sep=8pt},title={(b) Three-dimensional\\FEM error},title style={align=center},xlabel={Mesh diameter $h$},xtick={.25,.4,.6,.8},xticklabels={$0.25$,$0.4$,$0.6$,$0.8$},ytick={.01,.02,.05,.1,.2},yticklabels={$10^{-2}$,$2\!\times\!10^{-2}$,$5\!\times\!10^{-2}$,$10^{-1}$,$2\!\times\!10^{-1}$}]
        \addplot+[mark=none,rsoblue,mark=*] table[x=h,y=error] {fem3_s3.dat};
        \addlegendentry{$s=0.3$}
        \addplot+[mark=none,rsoorange,mark=*] table[x=h,y=error] {fem3_s5.dat};
        \addlegendentry{$s=0.5$}
        \addplot+[mark=none,rsogreen,mark=*] table[x=h,y=error] {fem3_s7.dat};
        \addlegendentry{$s=0.7$}
        \addplot+[mark=none,black,dashed] table[x=h,y=error] {fem3_reference.dat};
        \addlegendentry{$h^2$ reference}
      \end{axis}
      \node[anchor=south,yshift=.95cm] at (fem3axis.north) {\pgfplotslegendfromname{fem3_legend}};
    \end{tikzpicture}
  \end{minipage}

  \caption{Three-dimensional test: (a) level surfaces $u_2=0.2,0.4,0.6,0.8$
    of the exact solution in $B_1$, with a front sector removed for visibility;
    dashed circles indicate the boundary of $B_1$;
    (b) $L^2(B_1)$ errors for different $s$ and a second-order
    reference line.}
  \label{fig:fe-3d}
\end{figure}

In one dimension, we take $\Omega=(-1,1)$ and the exact solution
$u_2(x)=(1-x^2)^2\cosh x$ in $\Omega$, extended by zero outside.
We compute the right-hand side function directly from the explicit formula for $f_2$ in
Section~\ref{sec:one-dimensional}. We use uniform meshes with
$h=2^{-3},\ldots,2^{-7}$ and
$k_{\mathrm{op}}=0.25$. The computational domain for $L_{\kappa,j}$ is $(-10,10)$,
and we use three-point Gaussian quadrature to assemble the right-hand side vector.
Figure~\ref{fig:fe-2d}(a) shows the resulting $L^2$ errors.
In two and three dimensions, let $\Omega$ be the unit ball.
We consider the exact solution $u_2(x)=(1-|x|^2)_+^2$.
For the right-hand side function $f_2$, we use the first scheme
\eqref{eq:rhs-sinc-gauss} with $l=0.3$ and $m=28$.
The computational domain for $L_{\kappa,j}$ is $B_6$, with $k_{\mathrm{op}}=0.25$.
We assemble the right-hand side vector using deal.II's simplex
quadrature rule \texttt{QGaussSimplex<dim>(4)}.
Figure~\ref{fig:fe-2d}(b) reports the $L^2$ error for the finite element
approximation against the mesh size $h$.
Figure~\ref{fig:fe-3d} shows the three-dimensional level surfaces
$u_2=0.2,0.4,0.6,0.8$, together with
the $L^2$ error decay for different values of $s$.
We observed the second-order $L^2$ convergence in all three tests.

\FloatBarrier

\section{Conclusion}\label{sec:conclusion}
We have constructed solution--RHS pairs for problem~\eqref{eq:intro-problem} with
zero exterior data, together with RHS evaluations that are
independent of the PDE discretization. In one dimension, recursive
Fourier formulas yield finite representations involving modified
Bessel functions of the second kind. In two and three dimensions,
radial polynomial bumps admit nonoscillatory heat representations.
Under exact heat evaluation, the direct outer sinc rule converges
exponentially for $n\ge2$.
The correction rule has a uniform estimate requiring only
$u\in L^1\cap L^\infty$, which includes the case $n=1$, and its faster tail
decay rate reduces the balanced positive truncation index.
For $n=1$, the correction is bounded, and any boundary singularity
comes from the explicit term $b_1$.
The total-error decomposition accounts separately for errors in evaluating
the heat integral and $b_n$, as well as roundoff errors.

The numerical examples illustrate the accuracy and cost of the RHS
evaluations and demonstrate the use of the benchmarks in finite
element computations. We observe second-order convergence in the $L^2$ norm
in all three dimensions. For the tested parameters, the second split scheme
produces smaller errors at the same sinc spacing. At the target relative
accuracy, the first direct scheme is faster at most sampled points.
The second scheme is more efficient at some points
near the support boundary, particularly at $r=1$. These comparisons
indicate that the choice of formulation depends on the evaluation
point and the target accuracy.

\section*{Data availability}
No external empirical data were used. The numerical data were
generated by the computations described in Section~\ref{sec:numerics}.


\end{document}